\documentclass[pdflatex,sn-basic]{sn-jnl}

\usepackage{graphicx}%
\usepackage{multirow}%
\usepackage{amsmath,amssymb,amsfonts}%
\usepackage{amsthm}%
\usepackage{mathrsfs}%
\usepackage[title]{appendix}%
\usepackage{xcolor}%
\colorlet{blue}{black} 
\usepackage{placeins}
\usepackage{textcomp}%
\usepackage{manyfoot}%
\usepackage{booktabs}%
\usepackage{algorithm}%
\usepackage{algorithmicx}%
\usepackage{algpseudocode}%
\usepackage{listings}%
\usepackage{tikz}
\usepackage{subcaption}
\usepackage{stmaryrd}
\definecolor{darkgreen}{RGB}{0,100,0}
\usetikzlibrary{arrows.meta}

\let\originalincludegraphics\includegraphics
\RenewDocumentCommand{\includegraphics}{O{} m}{%
  \IfFileExists{#2}{\originalincludegraphics[#1]{#2}}{%
    \fbox{\parbox[c][3cm][c]{0.85\linewidth}{\centering\footnotesize
      Figure file not found:\\ \detokenize{#2}}}%
  }%
}

\newcommand{\F}{\mathcal{F}}

\theoremstyle{thmstyleone}%
\newtheorem{theorem}{Theorem}
\newtheorem{proposition}[theorem]{Proposition}%
\newtheorem{lemma}[theorem]{Lemma}

\theoremstyle{thmstyletwo}%
\newtheorem{remark}{Remark}%

\theoremstyle{thmstylethree}%

\begin{document}

\title[Hybrid two-scale residual diffusion]{Analysis of a continuous-trace hybrid two-scale method with residual-based artificial diffusion for convection-diffusion-reaction problems}


\author*[1,2]{\fnm{Enéas} \sur{Mendes de Jesus}}\email{eneas.jesus@ifes.edu.br}
\equalcont{These authors contributed equally to this work.}

\author[2]{\fnm{Lucia} \sur{Catabriga}}\email{lucia.catabriga@ufes.br}
\equalcont{These authors contributed equally to this work.}

\author[2,3]{\fnm{Isaac} \sur{P. Santos}}\email{isaac.santos@ufes.br}
\equalcont{These authors contributed equally to this work.}

\affil*[1]{\orgname{Federal Institute of Espírito Santo (IFES)}, \orgaddress{\street{660 Augusto Costa de Oliveira}, \city{Piúma}, \postcode{29285000}, \state{Espírito Santo}, \country{Brazil}}}

\affil[2]{\orgdiv{Postgraduate Program in Computer Science (PPGI)}, \orgname{Federal University of Espírito
Santo (UFES)}, \orgaddress{\street{Av. Fernando Ferrari, 514 - Goiabeiras}, \city{Vitória}, \postcode{29075-910}, \state{Espírito Santo}, \country{Brazil}}}

\affil[3]{\orgdiv{Department of Applied Mathematics (DMA)}, \orgname{Federal University of Espírito Santo
(UFES)}, \orgaddress{\street{BR-101, km 60 - Litorâneo}, \city{São Mateus}, \postcode{29932-540}, \state{Espírito Santo}, \country{Brazil}}}


\abstract{We present a continuous-trace hybrid two-scale
finite element formulation for convection-dominated
convection--diffusion--reaction problems.
A discontinuous piecewise linear resolved field is
enriched with cubic element bubbles and coupled through
an independent continuous piecewise linear trace on
the mesh skeleton. Drawing on the two-scale stabilization
mechanism of the Dynamic Diffusion formulation, a nonlinear residual-based
artificial diffusion operator acts on both approximation
scales within each element and contributes to the
normal-flux and penalty terms on the interfaces.
The enriched normal fluxes retain the bubble contribution.
Local static condensation eliminates the primal and
bubble unknowns, yielding a global system for the hybrid
trace at each linear solve. Dirichlet data are prescribed
on both the resolved primal and the trace.
We establish coercivity, stability,
existence of discrete solutions, uniqueness under a
sufficient mesh condition, and a first-order a priori
error estimate in the physical hybrid energy norm.
Numerical experiments on structured and unstructured
meshes investigate convergence rates for a smooth
manufactured solution and assess the approximation
of a manufactured outflow layer.}





\hypersetup{colorlinks=true,citecolor=black,linkcolor=black,urlcolor=black}
\maketitle

\section{Introduction}
Convection-dominated convection--diffusion--reaction problems
may exhibit boundary and interior layers whose thickness
is much smaller than the local mesh size.
Accurate numerical approximation requires control of
spurious oscillations without excessive smoothing of
these layers \citep{roos-stynes-tobiska:2008}.
In hybrid finite element formulations,
stabilization must address both the element-interior
fields and their coupling to an independent trace
on the mesh skeleton \citep{oikawa:2014}.

Bubble-enriched two-scale formulations represent the
unresolved scales via element-interior functions
that can be eliminated locally. Within this setting,
the Dynamic Diffusion (DD) formulation introduces a nonlinear
residual-based artificial diffusion operator acting on
both the resolved and unresolved scales to stabilize
the approximation of convection--diffusion--reaction
problems \citep{santos:2010-dd,valli:2018-dd}.
The analysis of continuous formulations includes
existence, stability and error estimates
\citep{santos:2021-dd}, with further uniqueness and
energy-error results developed in
\citet{santos:2026-energy}.
Related developments include a linearized adaptive
formulation \citep{du-hou-xie:2023-DD} and a modified
method with an optimal convergence rate
\citep{du-pan-xie:2026ModifiedDD}.
These contributions motivate the stabilization considered
here, while the hybrid coupling and the enriched
normal-flux terms require a separate analysis.

Employing a two-level framework with nested meshes,
\citet{arruda:2010-dd} introduces a discontinuous DD
formulation in which each coarse triangle is refined
into four fine triangles. In contrast, the discontinuous
formulation of \citet{jesus-santos:2024-dd} represents
the unresolved scale using element-interior bubbles,
combining artificial diffusion on both scales with
the local condensation of the bubble degrees of freedom.

A separate line of development concerns hybrid
formulations, which introduce an independent trace
to couple the elementwise approximations.
For elliptic problems, the locally discontinuous but
globally continuous method of
\citet{arruda-loula-almeida:2013} employs a continuous
trace on the mesh skeleton.
For convection--diffusion equations,
\citet{oikawa:2014} develops a primal hybridized
discontinuous Galerkin formulation with diffusion
penalties and upwinding, considering both continuous
and discontinuous trace spaces.

Here we study a continuous-trace hybrid two-scale
formulation for convection--diffusion--reaction problems.
The resolved field is discontinuous and piecewise affine,
the unresolved component is represented by one cubic
bubble per triangle, and the independent trace is
continuous and piecewise affine on the mesh skeleton.
A nonlinear residual-based artificial diffusion operator,
evaluated from the resolved primal, stabilizes both
approximation scales in the element interiors and their
coupling through the interface terms. The same artificial
diffusion is used in the element interiors and on the
interfaces, with the enriched normal fluxes retaining
the bubble contribution. Local static condensation
eliminates the primal and bubble degrees of freedom,
leaving a global system for the hybrid trace at each
linear solve.

The mathematical analysis concerns the nonlinear
variational problem with Dirichlet data
imposed strongly on both the resolved primal and the
hybrid trace. We establish coercivity, stability,
existence of discrete solutions, uniqueness under a
sufficient mesh condition, and a first-order a priori
error estimate in the physical hybrid energy norm.
The numerical experiments assess convergence rates
for a smooth manufactured solution and the approximation
of a manufactured outflow layer, using structured
and unstructured meshes in both cases.

The paper is organized as follows. Section~\ref{Sec-model-problem} introduces
the model problem and the discrete spaces.
Section~\ref{Sec-method-def} presents the stabilized
formulation, followed by the mathematical analysis
and the local condensation procedure.
The final sections present the numerical experiments
and the conclusions.

\begingroup

\section{Model problem and discrete spaces}
\label{Sec-model-problem}

Let $\Omega\subset\mathbb R^2$ be a bounded, connected polygonal
Lipschitz domain with boundary $\partial\Omega$. We consider
the convection--diffusion--reaction problem
\begin{equation}
\label{eq:model_problem}
\begin{aligned}
-\varepsilon\Delta u
+\boldsymbol b\cdot\boldsymbol{\nabla}u+cu
  &=f &&\text{in }\Omega,\\
u&=g_D &&\text{on }\partial\Omega,
\end{aligned}
\end{equation}
where $\varepsilon>0$ is the constant physical diffusion
coefficient, $\boldsymbol b$ is the convection field, $c$ is
the reaction coefficient, and $f$ is the source term. We assume
\begin{equation}
 \boldsymbol b\in W^{1,\infty}(\Omega)^2,\qquad
 c\in L^\infty(\Omega),\qquad f\in L^2(\Omega),
 \label{eq:coefficient_assumptions}
\end{equation}
and
\begin{equation}
 \rho:=c-\frac12\boldsymbol{\nabla}\cdot\boldsymbol b
 \ge0 \quad\text{almost everywhere in }\Omega.
 \label{eq:rho_assumption}
\end{equation}
The case $\rho=0$ is included.

For $g_D\in H^{1/2}(\partial\Omega)$, the weak formulation
of \eqref{eq:model_problem} is to find $u\in H^1(\Omega)$
with trace $g_D$ on $\partial\Omega$ such that
\begin{equation}
\label{eq:continuous_weak_problem}
A(u,v)=(f,v)_\Omega
\qquad\forall v\in H^1_0(\Omega),
\end{equation}
where
\begin{equation}
\label{eq:continuous_bilinear_form}
A(w,v):=
\varepsilon
(\boldsymbol{\nabla}w,\boldsymbol{\nabla}v)_\Omega
+(\boldsymbol b\cdot\boldsymbol{\nabla}w,v)_\Omega
+(cw,v)_\Omega.
\end{equation}
Here, $(\cdot,\cdot)_\Omega$ denotes the $L^2(\Omega)$
inner product, with its usual extension to vector fields,
and $\|\cdot\|_\Omega$ denotes the associated norm.

The assumptions in \eqref{eq:coefficient_assumptions}
ensure that $A$ is continuous on
$H^1(\Omega)\times H^1(\Omega)$.
For $v\in H^1_0(\Omega)$, integration by parts in the
convection term gives
\[
(\boldsymbol b\cdot\boldsymbol{\nabla}v,v)_\Omega
=
-\frac12
((\boldsymbol{\nabla}\cdot\boldsymbol b)v,v)_\Omega,
\]
since the boundary trace of $v$ vanishes. Consequently,
\begin{equation}
\label{eq:continuous_energy_identity}
A(v,v)
=
\varepsilon\|\boldsymbol{\nabla}v\|_\Omega^2
+\|\rho^{1/2}v\|_\Omega^2
\ge
\varepsilon\|\boldsymbol{\nabla}v\|_\Omega^2.
\end{equation}
The Poincaré inequality makes
$\|\boldsymbol{\nabla}\cdot\|_\Omega$
an equivalent norm on $H^1_0(\Omega)$. Thus,
\eqref{eq:continuous_energy_identity} establishes
coercivity on this space, and the Lax--Milgram theorem
yields existence and uniqueness of the weak solution
for homogeneous Dirichlet data; see
\cite[Lemma~25.2]{ern-guermond:2021}. The same conclusion holds for
$g_D\in H^{1/2}(\partial\Omega)$ by using an
$H^1(\Omega)$ lifting; see \cite[Section~31.2.2]{ern-guermond:2021}.

The discrete formulation allows nonhomogeneous Dirichlet data on both
the resolved primal and the hybrid trace. For simplicity, the discrete
analysis is restricted to homogeneous Dirichlet data.
Additional regularity of the exact solution will
be stated explicitly where needed for consistency and error estimates.

\subsection{Mesh and notation}

Let $\{\mathcal T_h\}_h$ be a conforming, shape-regular
family of affine triangular meshes of $\Omega$.
Denote by $\mathcal E_h^{\mathrm i}$ and
$\mathcal E_h^\partial$ the sets of interior and boundary
edges, respectively, and set
\[
 \mathcal E_h:=\mathcal E_h^{\mathrm i}\cup\mathcal E_h^\partial,
 \qquad
 \Gamma_h:=\bigcup_{e\in\mathcal E_h}\overline e.
\]
Thus, $\mathcal E_h$ is the collection of mesh edges
and $\Gamma_h$ is the mesh skeleton. We define
\begin{equation}
 h_K:=\operatorname{diam}(K),\qquad
 h:=\max_{K\in\mathcal T_h}h_K,\qquad
 h_e:=|e|.
 \label{eq:mesh-sizes}
\end{equation}
Shape regularity means that
\begin{equation}
 \sup_h\max_{K\in\mathcal T_h}\frac{h_K}{r_K}<\infty,
 \label{eq:mesh-shape-regularity}
\end{equation}
where $r_K$ is the radius of the inscribed circle of $K$.

The outward unit normal to $\partial K$ is denoted by
$\boldsymbol n_K$. The normal convection velocity and
the positive and negative parts of a scalar are defined by
\begin{equation}
 q_K:=\boldsymbol b\cdot\boldsymbol n_K,\qquad
 (q)_\pm:=\max\{\pm q,0\}.
 \label{eq:normal-convection}
\end{equation}

For an integer $m\ge0$, the broken Sobolev space is
\[
 H^m(\mathcal T_h):=
 \{v\in L^2(\Omega):v|_K\in H^m(K)
       \text{ for every }K\in\mathcal T_h\}.
\]
Differential operators on broken functions act elementwise;
in particular,
\begin{equation}
 (\boldsymbol{\nabla}_h v)|_K
 :=\boldsymbol{\nabla}(v|_K).
 \label{eq:broken-gradient}
\end{equation}
We use $(\cdot,\cdot)_K$ and
$\langle\cdot,\cdot\rangle_e$ for the $L^2$ inner products
on elements and edges, with associated norms
$\|\cdot\|_K$ and $\|\cdot\|_e$.
Integrals over $\partial K$ are sums over its three edges.

Throughout the paper, we use the convention
\begin{equation}
 \sum_{K,e}:=
 \sum_{K\in\mathcal T_h}\sum_{e\subset\partial K}.
 \label{eq:element-edge-sum}
\end{equation}
Each interior edge is counted twice, once for each adjacent
element, whereas each boundary edge is counted once.
Whenever a normal vector is involved, $\boldsymbol n_K$
denotes the outward unit normal of the element $K$.

\subsection{Two-scale setting and discrete spaces}\label{Sec-two-scale-setting}

Following the two-scale setting,
the enriched approximation is decomposed as
\begin{equation}
 u_E=u_h+u_B,
 \label{eq:two_scale_decomposition}
\end{equation}
where $u_h$ is the resolved component and $u_B$ represents
the unresolved scale through element bubbles.
An independent continuous hybrid trace $\lambda_h$
couples the elementwise approximations across the skeleton.

The discontinuous resolved space is
\begin{equation}
 V_h:=\{v_h\in L^2(\Omega):
       v_h|_K\in P_1(K)\quad\forall K\in\mathcal T_h\},
 \label{eq:resolved_space}
\end{equation}
where $P_1(K)$ denotes polynomials of total degree at most one.
For each triangle, define the cubic bubble
\begin{equation}
 b_K:=27\ell_{K,1}\ell_{K,2}\ell_{K,3},
 \label{eq:cubic_bubble}
\end{equation}
where $\ell_{K,i}$ are the barycentric coordinates. This function vanishes on $\partial K$ and equals one
at the barycenter. The bubble space is
\begin{equation}
 B_h:=\{v_B\in H^1_0(\Omega):
       v_B|_K\in\operatorname{span}\{b_K\}
       \quad\forall K\in\mathcal T_h\}.
 \label{eq:bubble_space}
\end{equation}
The local enriched space is the direct sum
\begin{equation}
 P_1(K)\oplus\operatorname{span}\{b_K\},
 \label{eq:local_enriched_space}
\end{equation}
because an affine function vanishing on $\partial K$
is identically zero; hence the decomposition is unique.

The continuous piecewise linear trace space is
\begin{equation}
 M_h:=\{\mu_h\in C^0(\Gamma_h):
       \mu_h|_e\in P_1(e)\quad\forall e\in\mathcal E_h\},
 \label{eq:trace_space}
\end{equation}
where $P_1(e)$ denotes polynomials of degree at most one
along $e$. The subspace satisfying homogeneous Dirichlet conditions is
\begin{equation}
 M_h^0:=\{\mu_h\in M_h:
         \mu_h=0\text{ on }\partial\Omega\}.
 \label{eq:homogeneous_trace_space}
\end{equation}

Let $g_{D,h}$ be a prescribed continuous piecewise affine
approximation of $g_D$ on the boundary mesh.
Writing $\mathcal V(K)$ for the vertices of $K$, define
\begin{eqnarray}
 V_h^{g_D}&:=&\{w_h\in V_h:
 w_h|_K(a)=g_{D,h}(a)
 \text{ for every }K
 \text{ and }a\in\mathcal V(K)\cap\partial\Omega\},
 \label{eq:primal-dirichlet-space}\\
 V_h^0&:=&\{v_h\in V_h:
 v_h|_K(a)=0
 \text{ for every }K
 \text{ and }a\in\mathcal V(K)\cap\partial\Omega\},
 \label{eq:primal-homogeneous-space}\\
 M_h^{g_D}&:=&\{\lambda_h\in M_h:
 \lambda_h=g_{D,h}\text{ on }\partial\Omega\}.
 \label{eq:trace-dirichlet-space}
\end{eqnarray}
Thus, in every triangle, the primal value is prescribed
at each vertex on $\partial\Omega$, even when the triangle
meets the boundary only at that vertex.
On boundary edges, the primal and trace coincide with
$g_{D,h}$ because they are affine and agree at both endpoints.

The test and trial spaces are, respectively,
\begin{equation}
 X_h:=V_h^0\times M_h^0\times B_h,
 \qquad
 X_h^{g_D}:=V_h^{g_D}\times M_h^{g_D}\times B_h.
 \label{eq:product_space}
\end{equation}
For $\boldsymbol v=(v_h,\mu_h,v_B)$, define
\begin{equation}
 v_E:=v_h+v_B,\qquad
 j_K(\boldsymbol v):=
 v_h|_{\partial K}-\mu_h|_{\partial K}.
 \label{eq:enriched_field_and_difference}
\end{equation}
Since the bubble vanishes on element boundaries,
\begin{equation}
 v_E|_{\partial K}=v_h|_{\partial K},\qquad
 v_E|_{\partial K}-\mu_h|_{\partial K}
 =j_K(\boldsymbol v).
 \label{eq:enriched_boundary_value}
\end{equation}
Its normal derivative need not vanish, and the interface
terms retain the full enriched normal derivative
\begin{equation}
 \partial_{n_K}v_E
 :=\boldsymbol{\nabla}v_E\cdot\boldsymbol n_K
 =\boldsymbol{\nabla}v_h\cdot\boldsymbol n_K
  +\boldsymbol{\nabla}v_B\cdot\boldsymbol n_K.
 \label{eq:enriched_normal_derivative}
\end{equation}

Before imposing boundary constraints, each triangle has
three primal coefficients, one bubble coefficient and
three vertex trace values. Only trace degrees of freedom
are shared between elements; primal and bubble unknowns
are eliminated locally by static condensation.

For every $v_h\in V_h$ and $v_B\in B_h$,
integration by parts gives
\begin{equation}
 (\boldsymbol{\nabla}v_h,\boldsymbol{\nabla}v_B)_K
 =-(\Delta v_h,v_B)_K
 +\langle\partial_{n_K}v_h,v_B\rangle_{\partial K}
 =0,
 \label{eq:affine-bubble-orthogonality}
\end{equation}
since $\Delta v_h=0$ in $K$ and $v_B=0$ on $\partial K$.
Consequently,
\begin{equation}
 \|\boldsymbol{\nabla}v_E\|_K^2
 =
 \|\boldsymbol{\nabla}v_h\|_K^2
 +\|\boldsymbol{\nabla}v_B\|_K^2.
 \label{eq:enriched-gradient-decomposition}
\end{equation}

\section{Continuous-trace hybrid two-scale formulation}
\label{Sec-method-def}

The proposed formulation incorporates residual-based artificial
diffusion inspired by the two-scale stabilization mechanism of
Dynamic Diffusion. The artificial diffusion acts on both the
resolved and bubble components, while additional interface terms
stabilize their coupling with the hybrid trace.
Its coefficient is evaluated elementwise from the resolved primal,
using the residual of the governing equation.

For $w_h\in V_h$, define
\begin{equation}
 R_K(w_h):=
 -\varepsilon\Delta w_h
 +\boldsymbol b\cdot\boldsymbol{\nabla}w_h+cw_h-f
 =\boldsymbol b\cdot\boldsymbol{\nabla}w_h+cw_h-f,
 \label{eq:primal_residual}
\end{equation}
where the last equality follows from $w_h|_K\in P_1(K)$.
The artificial-diffusion coefficient is
\begin{equation}
 \xi_K(w_h):=
 C_\mu\mu_K
 \frac{\|R_K(w_h)\|_K}
      {\|\boldsymbol{\nabla}w_h\|_K+\tau_{R}},
 \qquad \tau_{R}>0,
 \label{eq:revision-dd}
\end{equation}
where $C_\mu>0$ is a prescribed dimensionless intensity
parameter, fixed independently of the solution and mesh
refinement. The geometric length $\mu_K$ is prescribed
from the mesh and satisfies
\begin{equation}
 0<\mu_K\le C_{\mathrm{geo}}h_K
 \qquad\forall K\in\mathcal T_h,
 \label{eq:element_length_scale}
\end{equation}
with $C_{\mathrm{geo}} > 0$ independent of $h$.
The regularization parameter $\tau_{R}$ has the same
physical units as $\|\boldsymbol{\nabla}w_h\|_K$,
so $\xi_K$ has the units of diffusivity.
Moreover, $\xi_K\ge0$ and $\xi_K=0$ whenever $R_K(w_h)=0$.
The same coefficient $\xi_K(w_h)$ is used in the element
interiors and on the interfaces.

Using the enriched fields and primal--trace differences
defined in Section~\ref{Sec-two-scale-setting}, the physical hybrid bilinear form is
\begin{eqnarray}
 \mathcal B_0(\boldsymbol w,\boldsymbol v)
 &:=&
 \sum_K\left[
 \varepsilon(\boldsymbol{\nabla}w_E,
             \boldsymbol{\nabla}v_E)_K
 +(\boldsymbol b\cdot\boldsymbol{\nabla}w_E+cw_E,v_E)_K
 \right]\nonumber\\
 &&{}-\sum_{K,e}\varepsilon
 \left[
 \langle\partial_{n_K}w_E,j_K(\boldsymbol v)\rangle_e
 +\langle\partial_{n_K}v_E,j_K(\boldsymbol w)\rangle_e
 \right]\nonumber\\
 &&{}+\sum_{K,e}\frac{\sigma_0\varepsilon}{h_e}
 \langle j_K(\boldsymbol w),j_K(\boldsymbol v)\rangle_e
 \nonumber\\
 &&{}+\sum_{K,e}\left[
 \langle(q_K)_-j_K(\boldsymbol w),v_h\rangle_e
 -\langle(q_K)_+j_K(\boldsymbol w),\mu_h\rangle_e
 \right],
 \label{eq:physical_hybrid_form}
\end{eqnarray}
where $\sigma_0>0$ is the penalty parameter. The diffusion terms follow the symmetric interior penalty
structure \cite{arnold-etal:2002}, while convection is treated
by hybrid upwinding \cite{oikawa:2014}.
Here, the diffusive normal fluxes include the bubble contribution.

Artificial diffusion is added directly to the element-interior
and interface terms through the nonlinear operator
\begin{eqnarray}
 \mathcal D(\boldsymbol w;\boldsymbol v)
 &:=&
 \sum_K\xi_K(w_h)
 (\boldsymbol{\nabla}w_E,\boldsymbol{\nabla}v_E)_K
 \nonumber\\
 &&{}-\sum_{K,e}\xi_K(w_h)
 \left[
 \langle\partial_{n_K}w_E,j_K(\boldsymbol v)\rangle_e
 +\langle\partial_{n_K}v_E,j_K(\boldsymbol w)\rangle_e
 \right]\nonumber\\
 &&{}+\sum_{K,e}\frac{\sigma_0\xi_K(w_h)}{h_e}
 \langle j_K(\boldsymbol w),j_K(\boldsymbol v)\rangle_e.
 \label{eq:nonlinear_dd_operator}
\end{eqnarray}
This operator is nonlinear in $\boldsymbol w$ through
$\xi_K(w_h)$ and linear in $\boldsymbol v$.
Although evaluated from the resolved primal, the coefficient
acts on the full enriched field in the element interior.
Both normal derivatives retain the bubble contribution,
as defined in \eqref{eq:enriched_normal_derivative}. The element-interior term follows the two-scale diffusion
mechanism of DD, whereas the interface terms are introduced
through the symmetric interior penalty structure of the hybrid
formulation. All terms are dimensionally consistent.

The nonlinear continuous-trace hybrid formulation seeks
$\boldsymbol u_h=(u_h,\lambda_h,u_B)\in X_h^{g_D}$
such that
\begin{equation}
 \mathcal B_0(\boldsymbol u_h,\boldsymbol v)
 +\mathcal D(\boldsymbol u_h;\boldsymbol v)
 =F(\boldsymbol v)
 \qquad\forall\boldsymbol v\in X_h,
 \label{eq:nonlinear_hybrid_problem}
\end{equation}
where
\begin{equation}
 F(\boldsymbol v):=\sum_K(f,v_E)_K.
 \label{eq:hybrid_load}
\end{equation}

For the analysis, let $\xi=\{\xi_K\}_K$ be a prescribed
nonnegative coefficient array, and set
\begin{equation}
 a_K:=\varepsilon+\xi_K.
 \label{eq:volume_interface_diffusivities}
\end{equation}
Combining the physical and artificial contributions
gives the bilinear form
\begin{eqnarray}
 \mathcal B_{\xi}(\boldsymbol w,\boldsymbol v)
 &:=&
 \sum_K\left[
 a_K(\boldsymbol{\nabla}w_E,\boldsymbol{\nabla}v_E)_K
 +(\boldsymbol b\cdot\boldsymbol{\nabla}w_E+cw_E,v_E)_K
 \right]\nonumber\\
 &&{}-\sum_{K,e}a_K
 \left[
 \langle\partial_{n_K}w_E,j_K(\boldsymbol v)\rangle_e
 +\langle\partial_{n_K}v_E,j_K(\boldsymbol w)\rangle_e
 \right]\nonumber\\
 &&{}+\sum_{K,e}\frac{\sigma_0a_K}{h_e}
 \langle j_K(\boldsymbol w),j_K(\boldsymbol v)\rangle_e
 \nonumber\\
 &&{}+\sum_{K,e}\left[
 \langle(q_K)_-j_K(\boldsymbol w),v_h\rangle_e
 -\langle(q_K)_+j_K(\boldsymbol w),\mu_h\rangle_e
 \right].
 \label{eq:revision-form}
\end{eqnarray}
In particular,
\begin{equation}
 \mathcal B_{\xi(w_h)}
 (\boldsymbol w,\boldsymbol v)
 =
 \mathcal B_0(\boldsymbol w,\boldsymbol v)
 +\mathcal D(\boldsymbol w;\boldsymbol v).
 \label{eq:revision-form-2}
\end{equation}
Thus the form is bilinear for prescribed coefficients,
whereas the discrete problem is nonlinear because
these coefficients depend on the unknown resolved primal.

\section{Mathematical analysis}

We analyze the continuous-trace hybrid two-scale formulation
introduced in Section~\ref{Sec-method-def}, assuming homogeneous
Dirichlet data on both the resolved primal and the hybrid trace.
Thus, $g_D=g_{D,h}=0$, and the trial and test spaces coincide
with $X_h$.
We establish coercivity, stability, existence of
a discrete solution, uniqueness under a sufficient mesh
condition, and a priori first-order convergence in the
physical hybrid energy norm.
Throughout the analysis, $C_E$ denotes a common upper
bound for the enriched normal-flux constants over the
mesh family, and $\sigma_0>C_E$ is fixed.

\subsection{Discrete norms, energy identity and auxiliary estimates}

For $\boldsymbol v =(v_h,\mu_h,v_B)\in X_h$, define the auxiliary
mesh-dependent norm
\begin{equation}
 \|\boldsymbol v\|_X^2:=
 \|\boldsymbol{\nabla}_h v_E\|_\Omega^2
 +\sum_{K,e}h_e^{-1}\|v_h-\mu_h\|_e^2.
 \label{eq:revision-X-norm}
\end{equation}
This norm is independent of the diffusion coefficients. It is
used in the discrete Poincaré inequality and in the nonlinear existence and uniqueness
arguments.

For prescribed nonnegative coefficients $\xi_K$,
define the weighted energy norm
\begin{eqnarray}
 \|\boldsymbol v\|_{E;\xi}^2
 &:=&
 \sum_K(\varepsilon+\xi_K)
       \|\boldsymbol{\nabla}v_E\|_K^2
 +\sigma_0\sum_{K,e}
       \frac{\varepsilon+\xi_K}{h_e}
       \|v_h-\mu_h\|_e^2\nonumber\\
 &&{}+\|\rho^{1/2}v_E\|_\Omega^2
 +\frac12\sum_{K,e}
       \bigl\||q_K|^{1/2}(v_h-\mu_h)\bigr\|_e^2.
 \label{eq:revision-energy}
\end{eqnarray}
The coefficients remain unchanged when evaluating this
norm for different arguments.
Its terms account for diffusion in the element interior,
interface penalization, reaction and upwinding terms.
This norm is used in the energy identity and coercivity
estimate.

Setting $\xi_K=0$ gives the physical hybrid
energy norm used in the error analysis:
\begin{eqnarray}
 \|\boldsymbol{v} \|_{E,0}^2
 &:=&
 \varepsilon\|\boldsymbol{\nabla}_h v_E\|_\Omega^2
 +\sigma_0\varepsilon
       \sum_{K,e}h_e^{-1}\|v_h-\mu_h\|_e^2\nonumber\\
 &&{}+\|\rho^{1/2}v_E\|_\Omega^2
 +\frac12\sum_{K,e}
       \bigl\||q_K|^{1/2}(v_h-\mu_h)\bigr\|_e^2.
 \label{eq:ph1-physical-energy}
\end{eqnarray}
Thus $\|\boldsymbol{v}\|_{E,0}=\|\boldsymbol{v}\|_{E;0}$, and
\begin{equation}
 \varepsilon m_\sigma\|\boldsymbol{v}\|_X^2
 \le\|\boldsymbol{v}\|_{E,0}^2
 \le\|\boldsymbol{v}\|_{E;\xi}^2,
 \qquad m_\sigma:=\min\{1,\sigma_0\}.
 \label{eq:revision-norm-comparison}
\end{equation}

Since $v_E=v_h$ on $\partial K$, integration by parts
in the convection term and the identity
\begin{eqnarray*}
 \frac12q_Kv_h^2
 +(v_h-\mu_h)\bigl[(q_K)_-v_h-(q_K)_+\mu_h\bigr]
 &=&\frac12|q_K|(v_h-\mu_h)^2+\frac12q_K\mu_h^2
\end{eqnarray*}
yield the following energy identity
\begin{equation}
 \mathcal B_{\xi}(\boldsymbol v,\boldsymbol v)
 =
 \|\boldsymbol v\|_{E;\xi}^2
 -2\sum_{K,e}a_K
 \langle\partial_{n_K}v_E,j_K(\boldsymbol v)\rangle_e.
 \label{eq:revision-energy-identity}
\end{equation}
Here the contributions involving $q_K\mu_h^2$ cancel
on interior edges because $\mu_h$ is single-valued
and the adjacent outward normals are opposite;
they vanish on boundary edges because $\mu_h=0$.
The remaining convection contribution combines with
reaction through $\rho$ defined in
\eqref{eq:rho_assumption}.


\begin{lemma}[Enriched normal-flux estimate]
\label{lem:enriched-normal-flux}
Let $\mathcal T_h$ belong to a uniformly shape-regular
family of affine triangular meshes.
There exists $C_E>0$, depending only on the element
shapes and the local enriched space, such that
\begin{equation}
 \sum_{e\subset\partial K}
 h_e\|\partial_{n_K}v_E\|_e^2
 \le C_E\|\boldsymbol{\nabla}v_E\|_K^2,
 \qquad
 \forall v_E\in P_1(K)\oplus\operatorname{span}\{b_K\}.
 \label{eq:revision-enriched-flux}
\end{equation}
The constant is independent of $h$ and of the
physical and artificial diffusion coefficients.
\end{lemma}

\begin{proof}
    The enriched space in \eqref{eq:local_enriched_space}
is contained in $P_3(K)$, so
$\boldsymbol{\nabla}v_E|_K\in[P_2(K)]^2$. Since $h_e\le h_K$ and
$|\partial_{n_K}v_E|
\le|\boldsymbol{\nabla}v_E|$, we have
\[
 \sum_{e\subset\partial K}
 h_e\|\partial_{n_K}v_E\|_e^2
 \le h_K\|\boldsymbol{\nabla}v_E\|_{\partial K}^2.
\]
Applying the polynomial inverse trace inequality
\citep[Theorem~3, p.~2768]{warburton-hesthaven:2003}
to each component of the gradient, with $p=2$, gives
\begin{eqnarray*}
 h_K\|\boldsymbol{\nabla}v_E\|_{\partial K}^2
 &\le&
 6\frac{h_K|\partial K|}{|K|}
 \|\boldsymbol{\nabla}v_E\|_K^2
 =
 12\frac{h_K}{r_K}
 \|\boldsymbol{\nabla}v_E\|_K^2,
\end{eqnarray*}
where we used $|K|=r_K|\partial K|/2$.
The shape-regularity assumption
\eqref{eq:mesh-shape-regularity} bounds $h_K/r_K$
uniformly over the mesh family, proving
\eqref{eq:revision-enriched-flux} with $C_E$
independent of $h$.
Here $|\cdot|$ denotes the Euclidean norm for
vectors and the absolute value for scalars.
\end{proof}


This estimate controls the flux term in
\eqref{eq:revision-energy-identity}.
Appendix~\ref{app:enriched-flux-constant}
computes the optimal local constants directly
on the enriched space and verifies the penalty
condition on the experimental meshes.


\begin{lemma}[Discrete Poincaré inequality]
Under the domain and mesh assumptions of Section~2,
there exists $C_P>0$, depending only on $\Omega$ and
the mesh shape regularity, such that
\begin{equation}
 \|v_E\|_\Omega\le C_P\|\boldsymbol v\|_X
 \qquad\forall\boldsymbol v=(v_h,\mu_h,v_B)\in X_h.
 \label{eq:discrete-poincare}
\end{equation}
In particular, $C_P$ is independent of $h$ and of the
physical and artificial diffusion coefficients.
\end{lemma}

\begin{proof}
For an interior edge $e$ shared by $K^+$ and $K^-$,
define $[v_E]:=v_E|_{K^+}-v_E|_{K^-}$.
Since $|e|<\infty$, we have $L^2(e)\subset L^1(e)$.
For $w\in L^2(e)$, define the edge-average operator
\[
 M_e w:=\frac1{|e|}\int_e w\,ds,
\]
regarding $M_e w$ as a constant function on $e$.
By the Cauchy--Schwarz inequality,
\begin{equation}\label{eq-edge-average}
 \|M_e w\|_e^2
 =|e|\left|\frac1{|e|}\int_e w\,ds\right|^2
 =\frac1{|e|}\left|\int_e w\,ds\right|^2
 \le\frac1{|e|}
 \left(\int_e|w|^2\,ds\right)
 \left(\int_e1^2\,ds\right)
 =\|w\|_e^2.
\end{equation}
Applying
\cite[Theorem~10.6.12, Eq.~(10.6.14)]{brenner-scott:2008}
with $p=2$ and using \eqref{eq-edge-average}
with $w=[v_E]$ gives
\begin{eqnarray*}
 \|v_E\|_\Omega
 &\le&C\left[
 \|\boldsymbol{\nabla}_h v_E\|_\Omega
 +\left(
 \sum_{e\in\mathcal E_h^{\mathrm i}}
 h_e^{-1}\|[v_E]\|_e^2
 \right)^{1/2}
 +\left|\int_{\partial\Omega}v_E\,ds\right|
 \right].
\end{eqnarray*}
The last term is zero: by the spaces defined in
\eqref{eq:primal-homogeneous-space} and
\eqref{eq:bubble_space}, both $v_h$ and $v_B$
vanish on exterior edges.

Since the bubble vanishes on every element boundary
and $\mu_h$ is single-valued, the definitions in
\eqref{eq:enriched_field_and_difference} yield
\begin{eqnarray*}
 [v_E]
 &=&(v_h|_{K^+}-\mu_h)-(v_h|_{K^-}-\mu_h)
 =j_{K^+}(\boldsymbol v)-j_{K^-}(\boldsymbol v).
\end{eqnarray*}
Using $|a-b|^2\le2|a|^2+2|b|^2$ and integrating
over the edge gives
\[
 \|[v_E]\|_e^2
 \le
 2\|j_{K^+}(\boldsymbol v)\|_e^2
 +2\|j_{K^-}(\boldsymbol v)\|_e^2.
\]
Multiplying by $h_e^{-1}$ and summing over
interior edges, we obtain
\begin{eqnarray*}
 \sum_{e\in\mathcal E_h^{\mathrm i}}
 h_e^{-1}\|[v_E]\|_e^2
 \le
 2\sum_{e\in\mathcal E_h^{\mathrm i}}h_e^{-1}
 \left(
 \|j_{K^+}(\boldsymbol v)\|_e^2
 +\|j_{K^-}(\boldsymbol v)\|_e^2
 \right)
 \le
 2\sum_{K,e}h_e^{-1}\|j_K(\boldsymbol v)\|_e^2.
\end{eqnarray*}
Combining these estimates and applying Cauchy--Schwarz
in $\mathbb R^2$ gives
\begin{eqnarray*}
 \|v_E\|_\Omega
 &\le&C\left[
 \|\boldsymbol{\nabla}_h v_E\|_\Omega
 +\left(2
 \sum_{K,e}h_e^{-1}\|j_K(\boldsymbol v)\|_e^2
 \right)^{1/2}
 \right]\\
 &\le&\sqrt{3}\,C
 \left[
 \|\boldsymbol{\nabla}_h v_E\|_\Omega^2
 +\sum_{K,e}h_e^{-1}\|j_K(\boldsymbol v)\|_e^2
 \right]^{1/2}
 =C_P\|\boldsymbol v\|_X,
\end{eqnarray*}
where $C_P:=\sqrt{3}\,C$ is independent of $h$.
\end{proof}
The square roots of the expressions in
\eqref{eq:revision-X-norm},
\eqref{eq:revision-energy} and
\eqref{eq:ph1-physical-energy}
are absolutely homogeneous and satisfy the triangle
inequality, since each is the square root of a sum of squared
$L^2$ norms of linear mappings with prescribed
nonnegative weights.

If $\|\boldsymbol v\|_X=0$, discrete Poincaré gives
$v_E=0$. The direct sum in
\eqref{eq:local_enriched_space} then implies
$v_h=v_B=0$, while $j_K(\boldsymbol v)=0$ yields
$\mu_h=0$. Thus $\|\cdot\|_X$ is a norm on $X_h$.
For $\varepsilon>0$ and $\sigma_0>0$,
\eqref{eq:revision-norm-comparison} establishes positive
definiteness of the two energy seminorms as well.
Hence all three are norms, with $\xi$
held fixed in the weighted energy norm.


\subsection{Coercivity, stability and nonnegativity}

We establish coercivity with a constant independent
of the values of the artificial-diffusion coefficients. The norm comparison then yields coercivity in
$\|\cdot\|_X$ and an a priori stability bound
for every nonlinear discrete solution.


\begin{proposition}[Coercivity and stability]
Assume $\varepsilon>0$, $\rho\ge0$ and $\sigma_0>C_E$.
For every prescribed array of elementwise constant coefficients
$\xi_K\ge0$ and every $\boldsymbol v\in X_h$,
\begin{equation}\label{eq:revision-coercivity}
 \mathcal B_{\xi}(\boldsymbol v,\boldsymbol v)
 \ge\alpha_*\|\boldsymbol v\|_{E;\xi}^2,
 \qquad
 \alpha_*:=1-\sqrt{\frac{C_E}{\sigma_0}}>0.
\end{equation}
In particular, this estimate holds for
$\xi_K=\xi_K(w_h)$,
for every $\boldsymbol w=(w_h,\lambda_h,w_B)\in X_h$,
with $\alpha_*$ independent of $\boldsymbol w$.
Consequently, the norm comparison
\eqref{eq:revision-norm-comparison} gives
\begin{eqnarray}
 \mathcal B_{\xi(w_h)}
 (\boldsymbol v,\boldsymbol v)
 &\ge&\alpha_*\varepsilon m_\sigma
 \|\boldsymbol v\|_X^2.
 \label{coerciv-2}
\end{eqnarray}
These estimates also apply when
$\boldsymbol w=\boldsymbol v$.
Moreover, every solution $\boldsymbol u_h$ of the
nonlinear discrete problem with homogeneous Dirichlet
data on both the resolved primal and hybrid trace satisfies
\begin{equation}\label{eq:revision-stability}
 \|\boldsymbol u_h\|_X\le M:=
 \frac{C_P\|f\|_\Omega}
      {\alpha_*\varepsilon m_\sigma},
\end{equation}
where $m_\sigma$ is defined in
\eqref{eq:revision-norm-comparison}.
\end{proposition}

\begin{proof}
Since $\xi_K\ge0$ and $\varepsilon>0$,
we have $a_K>0$.
Weighted Cauchy--Schwarz and the enriched normal-flux
estimate \eqref{eq:revision-enriched-flux} give
\begin{eqnarray*}
 2\left|\sum_{K,e}a_K
 \langle\partial_{n_K}v_E,j_K(\boldsymbol v)\rangle_e\right|
 &\le&
 2\left(\sum_{K,e}a_Kh_e
       \|\partial_{n_K}v_E\|_e^2\right)^{1/2}
 \left(\sum_{K,e}\frac{a_K}{h_e}
       \|j_K(\boldsymbol v)\|_e^2\right)^{1/2}\\
 &\le&
 2\sqrt{C_E}
 \left(\sum_Ka_K
       \|\boldsymbol{\nabla}v_E\|_K^2\right)^{1/2}
 \left(\sum_{K,e}\frac{a_K}{h_e}
       \|j_K(\boldsymbol v)\|_e^2\right)^{1/2}.
\end{eqnarray*}
Young's inequality therefore yields, for every $\delta>0$,
\begin{eqnarray*}
 2\left|\sum_{K,e}a_K
 \langle\partial_{n_K}v_E,j_K(\boldsymbol v)\rangle_e\right|
 &\le&
 \delta\sum_Ka_K\|\boldsymbol{\nabla}v_E\|_K^2
 +\frac{C_E}{\delta}
 \sum_{K,e}\frac{a_K}{h_e}
       \|j_K(\boldsymbol v)\|_e^2.
\end{eqnarray*}
Inserting this bound into
\eqref{eq:revision-energy-identity} gives
\begin{eqnarray*}
 \mathcal B_{\xi}(\boldsymbol v,\boldsymbol v)
 &\ge&
 (1-\delta)\sum_Ka_K
       \|\boldsymbol{\nabla}v_E\|_K^2
 +\left(\sigma_0-\frac{C_E}{\delta}\right)
       \sum_{K,e}\frac{a_K}{h_e}
       \|j_K(\boldsymbol v)\|_e^2\\
 &&{}+\|\rho^{1/2}v_E\|_\Omega^2
 +\frac12\sum_{K,e}
       \bigl\||q_K|^{1/2}j_K(\boldsymbol v)\bigr\|_e^2.
\end{eqnarray*}
Choose $\delta=\sqrt{C_E/\sigma_0}<1$.
Then $1-\delta=\alpha_*$ and
$\sigma_0-C_E/\delta=\alpha_*\sigma_0$.
Since $0<\alpha_*<1$ and the reaction and upwind
contributions are nonnegative, it follows that
\[
 \mathcal B_{\xi}(\boldsymbol v,\boldsymbol v)
 \ge\alpha_*\|\boldsymbol v\|_{E;\xi}^2.
\]
The norm comparison \eqref{eq:revision-norm-comparison}
then proves \eqref{coerciv-2}, including for coefficients
evaluated at any prescribed primal $w_h$.

For stability, let
$\boldsymbol u_h=(u_h,\lambda_h,u_B)\in X_h$
be a nonlinear discrete solution.
The coefficients are evaluated at its resolved primal $u_h$.
Testing with $\boldsymbol u_h$ and using coercivity,
Eq. \eqref{eq:revision-norm-comparison}, Cauchy--Schwarz
and discrete Poincaré gives
\begin{eqnarray*}
 \alpha_*\varepsilon m_\sigma\|\boldsymbol u_h\|_X^2
 \le
 \mathcal B_{\xi(u_h)}
       (\boldsymbol u_h,\boldsymbol u_h)
 =(f,u_E)_\Omega
\le\|f\|_\Omega\|u_E\|_\Omega
 \le C_P\|f\|_\Omega\|\boldsymbol u_h\|_X.
\end{eqnarray*}
If $\|\boldsymbol u_h\|_X=0$, the stability bound
is immediate. Otherwise, division by
$\|\boldsymbol u_h\|_X$ proves
\eqref{eq:revision-stability}.
\end{proof}

The coercivity estimate is uniform with respect to the
artificial-diffusion coefficients, and the stability bound
holds for every nonlinear discrete solution, without
assuming uniqueness. Since $C_E$ is uniform over the mesh
family, a fixed choice $\sigma_0>C_E$ makes $\alpha_*>0$
independent of $h$.

For prescribed coefficients, define the artificial-diffusion
contribution by
\begin{equation}\label{eq:artificial-diffusion-form}
 d_{\xi}(\boldsymbol w,\boldsymbol v)
 :=\mathcal B_{\xi}(\boldsymbol w,\boldsymbol v)
   -\mathcal B_0(\boldsymbol w,\boldsymbol v).
\end{equation}
It includes diffusion in the element interior, enriched
normal-flux terms and interface penalization, and is treated
separately from the physical energy norm.
Although the coefficients are nonnegative, the normal-flux
terms may have either sign. The following lemma shows that
the complete artificial contribution is nonnegative.

\begin{lemma}[Nonnegativity of the artificial-diffusion contribution]
\label{lem:artificial-nonnegativity}
Assume elementwise constant coefficients
$\xi_K\ge0$ and $\sigma_0>C_E$.
Then, for every $\boldsymbol v\in X_h$,
\begin{equation}\label{eq:artificial-nonnegativity}
 d_{\xi}(\boldsymbol v,\boldsymbol v)
 \ge\alpha_*\left[
 \sum_K\xi_K\|\boldsymbol{\nabla}v_E\|_K^2
 +\sigma_0\sum_{K,e}\frac{\xi_K}{h_e}
       \|j_K(\boldsymbol v)\|_e^2
 \right]\ge0,
\end{equation}
where $\alpha_*$ is defined in
\eqref{eq:revision-coercivity}.
\end{lemma}

\begin{proof}
Subtracting the physical form from the full form
in \eqref{eq:artificial-diffusion-form} gives
\[
 d_{\xi}(\boldsymbol v,\boldsymbol v)
 =
 \sum_K\xi_K\|\boldsymbol{\nabla}v_E\|_K^2
 +\sigma_0\sum_{K,e}\frac{\xi_K}{h_e}
       \|j_K(\boldsymbol v)\|_e^2
 -2\sum_{K,e}\xi_K
       \langle\partial_{n_K}v_E,j_K(\boldsymbol v)\rangle_e.
\]
Weighted Cauchy--Schwarz and the enriched normal-flux
estimate \eqref{eq:revision-enriched-flux} yield
\begin{eqnarray*}
 2\left|\sum_{K,e}\xi_K
       \langle\partial_{n_K}v_E,j_K(\boldsymbol v)\rangle_e\right|
 &\le&
 2\sqrt{\frac{C_E}{\sigma_0}}
 \left(\sum_K\xi_K\|\boldsymbol{\nabla}v_E\|_K^2\right)^{1/2}
 \left(\sigma_0\sum_{K,e}\frac{\xi_K}{h_e}
       \|j_K(\boldsymbol v)\|_e^2\right)^{1/2}\\
 &\le&
 \sqrt{\frac{C_E}{\sigma_0}}\left[
 \sum_K\xi_K\|\boldsymbol{\nabla}v_E\|_K^2
 +\sigma_0\sum_{K,e}\frac{\xi_K}{h_e}
       \|j_K(\boldsymbol v)\|_e^2\right],
\end{eqnarray*}
where the last step uses $2ab\le a^2+b^2$.
Substitution proves \eqref{eq:artificial-nonnegativity}.
The normal derivative is the full enriched derivative
defined in \eqref{eq:enriched_normal_derivative}, so
the bubble flux is retained.
No division by $\xi_K$ is used;
hence the estimate also holds when this coefficient vanishes.
\end{proof}

\subsection{Properties of the artificial-diffusion coefficients}
\label{sec-Lipschitz-cont}

The next lemma gives a priori bounds for the resolved primal,
its residual and the artificial-diffusion coefficients.
In particular, it establishes $\xi_K(u_h)\le Ch_K$,
with $C$ independent of $h$, as required for the error estimate.

\begin{lemma}[Physical energy stability and artificial-diffusion bound]
\label{lem:ph1-stability-residual-dd}
Under the preceding assumptions, let
$\boldsymbol u_h=(u_h,\lambda_h,u_B)\in X_h$
be any solution of \eqref{eq:nonlinear_hybrid_problem}.
Then
\begin{equation}\label{eq:physical-energy-stability}
 \|\boldsymbol u_h\|_{E,0}
 \le\frac{C_P}{\alpha_*\sqrt{\varepsilon m_\sigma}}
 \|f\|_\Omega.
\end{equation}
Moreover, for every $K\in\mathcal T_h$,
\begin{equation}\label{eq:artificial-diffusion-bound}
 0\le\xi_K(u_h)
 \le C_\mu C_{\mathrm{geo}}h_K\left[
 \|\boldsymbol b\|_{L^\infty(\Omega)}
 +\left(
 \frac{\|c\|_{L^\infty(\Omega)}C_P^2}
      {\alpha_*\varepsilon m_\sigma}+1
 \right)\frac{\|f\|_\Omega}{\tau_R}
 \right],
\end{equation}
The constants $\alpha_*$, $m_\sigma$ and $C_P$ are
specified in \eqref{eq:revision-coercivity},
\eqref{eq:revision-norm-comparison} and
\eqref{eq:discrete-poincare}, respectively.
\end{lemma}

\begin{proof}
Testing the discrete equation with $\boldsymbol u_h$,
physical coercivity and
\eqref{eq:artificial-nonnegativity} give
\[
 \alpha_*\|\boldsymbol u_h\|_{E,0}^2
 \le\mathcal B_0(\boldsymbol u_h,\boldsymbol u_h)
 \le(f,u_E)_\Omega.
\]
Cauchy--Schwarz, discrete Poincaré and
\eqref{eq:revision-norm-comparison} yield
\[
 \alpha_*\|\boldsymbol u_h\|_{E,0}^2
 \le C_P\|f\|_\Omega\|\boldsymbol u_h\|_X
 \le\frac{C_P\|f\|_\Omega}
          {\sqrt{\varepsilon m_\sigma}}
       \|\boldsymbol u_h\|_{E,0}.
\]
Division when the energy norm is nonzero proves
\eqref{eq:physical-energy-stability}; the zero case
is immediate.

To estimate the artificial coefficient, first apply
discrete Poincaré to $(u_h,\lambda_h,0)\in X_h$.
The gradient decomposition
\eqref{eq:enriched-gradient-decomposition} and
the stability bound \eqref{eq:revision-stability} give
\begin{equation}\label{estim-uh-norm-omega}
     \|u_h\|_\Omega
 \le C_P\|(u_h,\lambda_h,0)\|_X
 \le C_P\|\boldsymbol u_h\|_X
 \le\frac{C_P^2\|f\|_\Omega}
          {\alpha_*\varepsilon m_\sigma}.
\end{equation}
Using the residual definition \eqref{eq:primal_residual} in \eqref{eq:revision-dd}
and applying the triangle inequality, we obtain
\[
 \xi_K(u_h)
 \le C_\mu\mu_K\left[
 \|\boldsymbol b\|_{L^\infty(K)}
 \frac{\|\boldsymbol{\nabla}u_h\|_K}
      {\|\boldsymbol{\nabla}u_h\|_K+\tau_R}
 +\frac{\|c\|_{L^\infty(K)}\|u_h\|_K+\|f\|_K}
       {\|\boldsymbol{\nabla}u_h\|_K+\tau_R}
 \right].
\]
The gradient ratio is at most one, and the
denominator is bounded below by $\tau_R>0$.
Bounding the local quantities by their global
counterparts, using the preceding primal estimate \eqref{estim-uh-norm-omega}
and $\mu_K\le C_{\mathrm{geo}}h_K$, proves
\eqref{eq:artificial-diffusion-bound}.
\end{proof}

\begin{lemma}[Lipschitz continuity of the artificial-diffusion coefficients]
\label{lem:coefficient-lipschitz}
Under the preceding model and mesh assumptions, let
$\tau_R>0$ and define, for any $M\ge0$,
\begin{equation}
 \mathbb B_M:=\{\boldsymbol w\in X_h:
                  \|\boldsymbol w\|_X\le M\}.
 \label{eq:coefficient-ball}
\end{equation}
For every $\boldsymbol w=(w_h,\lambda_h,w_B)$ and
$\boldsymbol z=(z_h,\eta_h,z_B)$ in $\mathbb B_M$,
\begin{equation}
 \max_{K\in\mathcal T_h}|\xi_K(w_h)-\xi_K(z_h)|
 \le hL_M\|\boldsymbol w-\boldsymbol z\|_X,
 \label{eq:revision-coefficient-lipschitz}
\end{equation}
where
\begin{eqnarray}
 L_M&:=&C_\mu C_{\mathrm{geo}}\left[
 \frac{\|\boldsymbol b\|_{L^\infty(\Omega)}
       +\|c\|_{L^\infty(\Omega)}C_P}{\tau_R}
 +\frac{
 \bigl(\|\boldsymbol b\|_{L^\infty(\Omega)}
       +\|c\|_{L^\infty(\Omega)}C_P\bigr)M
 +\|f\|_\Omega}{\tau_R^2}\right].
 \label{eq:coefficient-lipschitz-constant}
\end{eqnarray}
For fixed $M$, data, $C_\mu$ and $\tau_R$,
the constant $L_M$ is independent of $h$.
In particular, the coefficient maps are Lipschitz
continuous on every bounded ball of $X_h$.
\end{lemma}

\begin{proof}
Let $\boldsymbol w=(w_h,\lambda_h,w_B)$ and
$\boldsymbol z=(z_h,\eta_h,z_B)$ belong to $\mathbb B_M$.
Using \eqref{eq:enriched-gradient-decomposition} and
the definition \eqref{eq:revision-X-norm}, we obtain
\[
 \|\boldsymbol{\nabla}_h(w_h-z_h)\|_\Omega
 \le\|\boldsymbol w-\boldsymbol z\|_X.
\]
Applying discrete Poincaré \eqref{eq:discrete-poincare}
to $(w_h-z_h,\lambda_h-\eta_h,0)\in X_h$ and using
the same gradient decomposition \eqref{eq:enriched-gradient-decomposition} gives
\[
 \|w_h-z_h\|_\Omega
 \le C_P\|(w_h-z_h,\lambda_h-\eta_h,0)\|_X
 \le C_P\|\boldsymbol w-\boldsymbol z\|_X.
\]
Since the source is the same for both inputs,
the residual definition \eqref{eq:primal_residual} yields
\[
 R_K(w_h)-R_K(z_h)
 =\boldsymbol b\cdot\boldsymbol{\nabla}(w_h-z_h)
  +c(w_h-z_h).
\]
Consequently, for every $K\in\mathcal T_h$,
\begin{eqnarray*}
 \|R_K(w_h)-R_K(z_h)\|_K
 &\le&
 \|\boldsymbol b\|_{L^\infty(\Omega)}
 \|\boldsymbol{\nabla}(w_h-z_h)\|_K
 +\|c\|_{L^\infty(\Omega)}\|w_h-z_h\|_K\\
 &\le&
 \left(\|\boldsymbol b\|_{L^\infty(\Omega)}
       +\|c\|_{L^\infty(\Omega)}C_P\right)
 \|\boldsymbol w-\boldsymbol z\|_X,
\end{eqnarray*}
where the local norms are bounded by their global
counterparts before applying the preceding estimates.
The reverse triangle inequality also gives
\[
 \left|\|R_K(w_h)\|_K-\|R_K(z_h)\|_K\right|
 \le\|R_K(w_h)-R_K(z_h)\|_K
\]
and
\[
 \left|\|\boldsymbol{\nabla}w_h\|_K
       -\|\boldsymbol{\nabla}z_h\|_K\right|
 \le\|\boldsymbol{\nabla}(w_h-z_h)\|_K
 \le\|\boldsymbol w-\boldsymbol z\|_X.
\]

We also need a bound on the residual of one input.
Applying the primal estimates above to $\boldsymbol z$
and $\boldsymbol0$, and using
$\|\boldsymbol z\|_X\le M$, gives
\[
 \|\boldsymbol{\nabla}_h z_h\|_\Omega\le M,
 \qquad
 \|z_h\|_\Omega\le C_PM.
\]
Therefore,
\begin{eqnarray*}
 \|R_K(z_h)\|_K
 &\le&
 \|\boldsymbol b\|_{L^\infty(\Omega)}
 \|\boldsymbol{\nabla}z_h\|_K
 +\|c\|_{L^\infty(\Omega)}\|z_h\|_K+\|f\|_K\\
 &\le&
 \left(\|\boldsymbol b\|_{L^\infty(\Omega)}
       +\|c\|_{L^\infty(\Omega)}C_P\right)M
 +\|f\|_\Omega.
\end{eqnarray*}

To compare the coefficients, add and subtract the quotient
with numerator $\|R_K(z_h)\|_K$ and denominator
$\|\boldsymbol{\nabla}w_h\|_K+\tau_R$. This gives
\begin{eqnarray*}
 \xi_K(w_h)-\xi_K(z_h)
 &=&C_\mu\mu_K\left[
 \frac{\|R_K(w_h)\|_K-\|R_K(z_h)\|_K}
      {\|\boldsymbol{\nabla}w_h\|_K+\tau_R}\right.\\
 &&\left.{}+\|R_K(z_h)\|_K
 \left(
 \frac1{\|\boldsymbol{\nabla}w_h\|_K+\tau_R}
 -\frac1{\|\boldsymbol{\nabla}z_h\|_K+\tau_R}
 \right)\right].
\end{eqnarray*}
The difference of reciprocals satisfies
\[
 \left|
 \frac1{\|\boldsymbol{\nabla}w_h\|_K+\tau_R}
 -\frac1{\|\boldsymbol{\nabla}z_h\|_K+\tau_R}
 \right|
 =
 \frac{
 \left|\|\boldsymbol{\nabla}z_h\|_K
       -\|\boldsymbol{\nabla}w_h\|_K\right|}
 {(\|\boldsymbol{\nabla}w_h\|_K+\tau_R)
  (\|\boldsymbol{\nabla}z_h\|_K+\tau_R)}.
\]
Since each denominator factor is at least $\tau_R>0$,
the reverse triangle inequalities imply
\[
 |\xi_K(w_h)-\xi_K(z_h)|
 \le C_\mu\mu_K\left[
 \frac{\|R_K(w_h)-R_K(z_h)\|_K}{\tau_R}
 +\frac{\|R_K(z_h)\|_K}{\tau_R^2}
       \|\boldsymbol{\nabla}(w_h-z_h)\|_K
 \right].
\]
Substituting the preceding estimates yields
\begin{eqnarray*}
 |\xi_K(w_h)-\xi_K(z_h)|
 &\le&C_\mu\mu_K\left[
 \frac{\|\boldsymbol b\|_{L^\infty(\Omega)}
       +\|c\|_{L^\infty(\Omega)}C_P}{\tau_R}\right.\\
 &&\left.{}+
 \frac{
 \bigl(\|\boldsymbol b\|_{L^\infty(\Omega)}
       +\|c\|_{L^\infty(\Omega)}C_P\bigr)M
 +\|f\|_\Omega}{\tau_R^2}
 \right]\|\boldsymbol w-\boldsymbol z\|_X.
\end{eqnarray*}
Finally, \eqref{eq:element_length_scale} gives
$\mu_K\le C_{\mathrm{geo}}h_K\le C_{\mathrm{geo}}h$.
Using \eqref{eq:coefficient-lipschitz-constant}
and taking the maximum over $K$ proves
\eqref{eq:revision-coefficient-lipschitz}.
No division by a residual or gradient norm is used,
so the argument remains valid when either vanishes.
\end{proof}

\subsection{Existence of a discrete solution}

We prove existence by constructing a continuous iteration map
that leaves a closed ball invariant and applying Brouwer's
fixed-point theorem. A related construction is presented in
\cite[Section~8.7]{brenner-scott:2008}. Further fixed-point
arguments appear in
\cite{santos:2021-dd,gudi-etal:2022,gomez-vargas-etal:2023},
with different operator constructions and assumptions.

We use coercivity in $\|\cdot\|_X$ from
\eqref{coerciv-2}, with
$\gamma:=\alpha_*\varepsilon m_\sigma>0$.
This constant is independent of the primal used
to evaluate the artificial-diffusion coefficients.
The stability radius $M$ is defined in
\eqref{eq:revision-stability}.

\begin{proposition}[Existence]
Under the preceding hypotheses on the model, mesh
and discrete spaces, with $\varepsilon>0$, $\rho\ge0$,
$\tau_R>0$ and $\sigma_0>C_E$, the nonlinear hybrid
two-scale problem \eqref{eq:nonlinear_hybrid_problem}
admits at least one solution $\boldsymbol u_h\in X_h$.
\end{proposition}

\begin{proof}
For each prescribed triple
$\boldsymbol w=(w_h,\lambda_h,w_B)\in X_h$,
evaluate the artificial-diffusion coefficients at $w_h$
and consider the auxiliary linear problem: find
$\boldsymbol y = (y_h, \eta_h, y_B) \in X_h$, with $y_E = y_h + y_B$, such that
\begin{equation}\label{eq-aux-lin-prob}
    \mathcal B_{\xi(w_h)}
       (\boldsymbol y,\boldsymbol v)
 =F(\boldsymbol v)
 \qquad\forall\boldsymbol v\in X_h.
\end{equation}
The problem \eqref{eq-aux-lin-prob} is linear in
$\boldsymbol y$ because its coefficients are evaluated
at the prescribed input $w_h$, rather than at the unknown $y_h$. Coercivity \eqref{coerciv-2} implies that the homogeneous
problem associated with \eqref{eq-aux-lin-prob} has only
the zero solution. Since the trial and test spaces coincide and have finite dimension, the associated matrix is square and invertible.

We therefore define the iteration map
$\mathscr S_h:X_h\to X_h$ by
$\mathscr S_h(\boldsymbol w):=\boldsymbol y$.
Its value is the full solution triple of the auxiliary
problem \eqref{eq-aux-lin-prob}, containing the resolved primal, hybrid trace
and bubble components.

Testing \eqref{eq-aux-lin-prob} with $\boldsymbol v=\mathscr S_h(\boldsymbol w)$
and using coercivity \eqref{coerciv-2},
Cauchy--Schwarz and discrete Poincaré
\eqref{eq:discrete-poincare} gives
\[
 \gamma\|\mathscr S_h(\boldsymbol w)\|_X^2
 \le(f,y_E)_\Omega
 \le\|f\|_\Omega\|y_E\|_\Omega
 \le C_P\|f\|_\Omega\|\mathscr S_h(\boldsymbol w)\|_X.
\]
Dividing when $\mathscr S_h(\boldsymbol w)\ne\boldsymbol0$,
and noting that the zero case is immediate, we obtain
\begin{equation}\label{closed-ball}
 \|\mathscr S_h(\boldsymbol w)\|_X
 \le\frac{C_P\|f\|_\Omega}{\gamma}
 =M
 \qquad\forall\boldsymbol w\in X_h.
\end{equation}
Hence the image of $\mathscr S_h$ lies in the closed
ball of radius $M$, independently of its input.


We now verify continuity of the restriction of $\mathscr S_h$
to the ball $\mathbb B_M$ defined in
\eqref{eq:coefficient-ball}, with $M$ given by
\eqref{eq:revision-stability}.
Fix the mesh and consider an arbitrary sequence
$\boldsymbol w^{(m)}\in\mathbb B_M$ converging to
$\boldsymbol w\in\mathbb B_M$ in $\|\cdot\|_X$ norm.
We must show that
$\mathscr S_h(\boldsymbol w^{(m)})\to
 \mathscr S_h(\boldsymbol w)$ in the same norm.

By Lemma~\ref{lem:coefficient-lipschitz},
\[
 \max_{K\in\mathcal T_h}
 |\xi_K(w_h^{(m)})-\xi_K(w_h)|
 \le hL_M\|\boldsymbol w^{(m)}-\boldsymbol w\|_X
 \longrightarrow0.
\]
\begin{equation}\label{converg-artif-difs}
    \xi_K(w_h^{(m)})\longrightarrow\xi_K(w_h).
\end{equation}

It remains to show that \eqref{converg-artif-difs}
implies
$\mathscr S_h(\boldsymbol w^{(m)})\to
 \mathscr S_h(\boldsymbol w)$ in $\|\cdot\|_X$.
Choose a fixed basis
$\{\boldsymbol{v}_1,\ldots,\boldsymbol{v}_{N_h}\}$ of $X_h$ and write
\[
 \mathscr S_h(\boldsymbol w)
 =\sum_{j=1}^{N_h}y_j(\boldsymbol w)\boldsymbol{v}_j.
\]
The auxiliary problem is equivalent to
\[
 A(\boldsymbol w)\mathbf y(\boldsymbol w)=\mathbf F,
\]
where
\[
 A_{ij}(\boldsymbol w)
 :=\mathcal B_{\xi(w_h)}(\boldsymbol{v}_j,\boldsymbol{v}_i),
 \qquad
 \mathbf F_i:=F(\boldsymbol{v}_i).
\]
Each matrix entry depends continuously on the
artificial-diffusion coefficients, including the enriched normal-flux and penalty contributions. Thus, \eqref{converg-artif-difs} implies
$$
A(\boldsymbol w^{(m)})\to A(\boldsymbol w).
$$
These matrices are invertible by the preceding
coercivity argument. Continuity of matrix inversion gives
\[
 \mathbf y(\boldsymbol w^{(m)})
 =A(\boldsymbol w^{(m)})^{-1}\mathbf F
 \longrightarrow
 A(\boldsymbol w)^{-1}\mathbf F
 =\mathbf y(\boldsymbol w).
\]
Since the mesh and basis are fixed, convergence of the finite-dimensional coefficient vectors implies convergence
in $\|\cdot\|_X$. Hence
\[
 \|\mathscr S_h(\boldsymbol w^{(m)})
       -\mathscr S_h(\boldsymbol w)\|_X
 \longrightarrow0,
\]
proving continuity of $\mathscr S_h$ on $\mathbb B_M$.


We can now apply Brouwer's theorem. If $f\ne0$, the closed ball
$\mathbb B_M$ is nonempty, compact and convex, since $X_h$ is
finite-dimensional. The preceding bound gives
$\mathscr S_h(\mathbb B_M)\subset\mathbb B_M$.
Brouwer's theorem therefore provides a fixed point
$\boldsymbol u_h\in\mathbb B_M$ satisfying
\[
 \mathscr S_h(\boldsymbol u_h)=\boldsymbol u_h.
\]
By \eqref{eq-aux-lin-prob}, this fixed point satisfies
\[
 \mathcal B_{\xi(u_h)}
       (\boldsymbol u_h,\boldsymbol v)
 =F(\boldsymbol v)
 \qquad\forall\boldsymbol v\in X_h,
\]
and hence solves \eqref{eq:nonlinear_hybrid_problem}.

If $f=0$, the zero triple is a solution.
Moreover, \eqref{eq:revision-stability} implies
$\|\boldsymbol u_h\|_X=0$ for every solution,
so $\boldsymbol u_h=\boldsymbol0$.
\end{proof}

\subsection{Uniqueness of the discrete solution}

We establish a sufficient condition for uniqueness using
the iteration map $\mathscr S_h$ introduced in the existence
proof. By \eqref{eq:revision-stability}, every discrete
solution belongs to $\mathbb B_M$ and is a fixed point
of this map. It therefore suffices to prove that
$\mathscr S_h$ is a contraction on $\mathbb B_M$.

We combine the coefficient estimate
\eqref{eq:revision-coefficient-lipschitz} with a bound
on the difference between the associated bilinear forms,
including the enriched normal-flux and penalty terms.
The next lemma compares the auxiliary bilinear forms
associated with two inputs $\boldsymbol w,\boldsymbol z\in X_h$ of the solution
map $\mathscr S_h$.
Their resolved primal components $w_h$ and $z_h$
determine two sets of artificial-diffusion coefficients.
The arguments $\boldsymbol y,\boldsymbol v\in X_h$ are kept the same in both
forms, so that the comparison isolates the effect of
changing these coefficients.
In particular, the coefficients are not recomputed
at the primal component of $\boldsymbol y$.
This estimate will be used to compare the auxiliary
solutions $\mathscr S_h(\boldsymbol w)$ and $\mathscr S_h(\boldsymbol z)$.

The next lemma bounds the change in the hybrid
bilinear form caused by evaluating the artificial-diffusion
coefficients at two different inputs of $\mathscr S_h$,
while keeping both arguments of the form unchanged.

\begin{lemma}[Dependence of the hybrid form on the
artificial-diffusion coefficients]
\label{lem:hybrid-form-coefficient-dependence}
Let $\boldsymbol w=(w_h,\lambda_h,w_B)$ and
$\boldsymbol z=(z_h,\eta_h,z_B)$ be arbitrary inputs in $X_h$.
For every $\boldsymbol y,\boldsymbol v\in X_h$,
\begin{equation}\label{eq:hybrid-form-coefficient-dependence}
 \left|
 \mathcal B_{\xi(w_h)}(\boldsymbol y,\boldsymbol v)
 -\mathcal B_{\xi(z_h)}(\boldsymbol y,\boldsymbol v)
 \right|
 \le C_{\rm art}
 \max_{K\in\mathcal T_h}|\xi_K(w_h)-\xi_K(z_h)|
 \|\boldsymbol y\|_X\|\boldsymbol v\|_X,
\end{equation}
where $C_{\rm art}:=1+2\sqrt{C_E}+\sigma_0$.
For a fixed penalty parameter and a uniformly
shape-regular mesh family, this constant is independent
of $h$, of the inputs and of the values of the
artificial-diffusion coefficients.
\end{lemma}

\begin{proof}
We compare the two forms at the same arguments
$\boldsymbol y,\boldsymbol v$.
Only the artificial-diffusion coefficients change,
so the physical diffusion, convection, reaction and
upwind contributions cancel.
Subtraction gives
\[
\begin{aligned}
 &\mathcal B_{\xi(w_h)}(\boldsymbol y,\boldsymbol v)
 -\mathcal B_{\xi(z_h)}(\boldsymbol y,\boldsymbol v)
 =
 \sum_K[\xi_K(w_h)-\xi_K(z_h)]
 (\boldsymbol{\nabla}y_E,\boldsymbol{\nabla}v_E)_K\\
 &-\sum_{K,e}[\xi_K(w_h)-\xi_K(z_h)]
 \langle\partial_{n_K}y_E,j_K(\boldsymbol v)\rangle_e
 -\sum_{K,e}[\xi_K(w_h)-\xi_K(z_h)]
 \langle\partial_{n_K}v_E,j_K(\boldsymbol y)\rangle_e\\
 &+\sigma_0\sum_{K,e}
 \frac{\xi_K(w_h)-\xi_K(z_h)}{h_e}
 \langle j_K(\boldsymbol y),j_K(\boldsymbol v)\rangle_e.
\end{aligned}
\]
Both normal derivatives include the bubble contribution,
as defined in \eqref{eq:enriched_normal_derivative}.

For the element-interior term, Cauchy--Schwarz and
\eqref{eq:revision-X-norm} give
\[
\begin{aligned}
 &\left|
 \sum_K[\xi_K(w_h)-\xi_K(z_h)]
 (\boldsymbol{\nabla}y_E,\boldsymbol{\nabla}v_E)_K
 \right|\\
 &\quad\le
 \max_K|\xi_K(w_h)-\xi_K(z_h)|
 \left(\sum_K\|\boldsymbol{\nabla}y_E\|_K^2\right)^{1/2}
 \left(\sum_K\|\boldsymbol{\nabla}v_E\|_K^2\right)^{1/2}\\
 &\quad\le
 \max_K|\xi_K(w_h)-\xi_K(z_h)|
 \|\boldsymbol y\|_X\|\boldsymbol v\|_X.
\end{aligned}
\]

For the first normal-flux term, weighted
Cauchy--Schwarz gives
\[
\begin{aligned}
 &\left|
 \sum_{K,e}[\xi_K(w_h)-\xi_K(z_h)]
 \langle\partial_{n_K}y_E,j_K(\boldsymbol v)\rangle_e
 \right|\\
 &\quad\le
 \max_K|\xi_K(w_h)-\xi_K(z_h)|
 \left(\sum_{K,e}h_e\|\partial_{n_K}y_E\|_e^2\right)^{1/2}
 \left(\sum_{K,e}h_e^{-1}\|j_K(\boldsymbol v)\|_e^2\right)^{1/2}\\
 &\quad\le
 \sqrt{C_E}\,
 \max_K|\xi_K(w_h)-\xi_K(z_h)|
 \|\boldsymbol y\|_X\|\boldsymbol v\|_X,
\end{aligned}
\]
where the last step uses
\eqref{eq:revision-enriched-flux} and
\eqref{eq:revision-X-norm}.
Interchanging $\boldsymbol y$ and $\boldsymbol v$
gives the same bound for the second normal-flux term.

Finally, the penalty contribution satisfies
\[
\begin{aligned}
 &\sigma_0\left|
 \sum_{K,e}\frac{\xi_K(w_h)-\xi_K(z_h)}{h_e}
 \langle j_K(\boldsymbol y),j_K(\boldsymbol v)\rangle_e
 \right|\\
 &\quad\le
 \sigma_0\max_K|\xi_K(w_h)-\xi_K(z_h)|
 \left(\sum_{K,e}h_e^{-1}\|j_K(\boldsymbol y)\|_e^2\right)^{1/2}
 \left(\sum_{K,e}h_e^{-1}\|j_K(\boldsymbol v)\|_e^2\right)^{1/2}\\
 &\quad\le
 \sigma_0\max_K|\xi_K(w_h)-\xi_K(z_h)|
 \|\boldsymbol y\|_X\|\boldsymbol v\|_X.
\end{aligned}
\]
Adding the four bounds proves
\eqref{eq:hybrid-form-coefficient-dependence}
with $C_{\rm art}=1+2\sqrt{C_E}+\sigma_0$.
\end{proof}

\begin{proposition}[Uniqueness]
Assume the hypotheses of the existence result and
suppose that
\begin{equation}\label{eq:uniqueness-condition}
 \frac{C_{\rm art}hL_MM}{\gamma}<1,
\end{equation}
where $L_M$ and $C_{\rm art}$ are given in
Lemma~\ref{lem:coefficient-lipschitz} and
Lemma~\ref{lem:hybrid-form-coefficient-dependence},
respectively, $\gamma=\alpha_*\varepsilon m_\sigma$
and $M$ is defined in \eqref{eq:revision-stability}.
Then the nonlinear hybrid two-scale problem has a unique
solution in $X_h$.
\end{proposition}

\begin{proof}
We first show that the iteration map $\mathscr S_h$
is a contraction on $\mathbb B_M$.
Choose arbitrary inputs
$\boldsymbol w=(w_h,\lambda_h,w_B)$ and
$\boldsymbol z=(z_h,\eta_h,z_B)$ in $\mathbb B_M$.
By \eqref{eq-aux-lin-prob}, their outputs satisfy
\[
 \mathcal B_{\xi(w_h)}
 \bigl(\mathscr S_h(\boldsymbol w),\boldsymbol v\bigr)
 =F(\boldsymbol v)
 \qquad\forall\boldsymbol v\in X_h
\]
and
\[
 \mathcal B_{\xi(z_h)}
 \bigl(\mathscr S_h(\boldsymbol z),\boldsymbol v\bigr)
 =F(\boldsymbol v)
 \qquad\forall\boldsymbol v\in X_h.
\]

Subtracting these equations with the same test
$\boldsymbol v$ eliminates the source.
To separate the change in the output from the change
in the coefficients, add and subtract
$\mathcal B_{\xi(w_h)}
(\mathscr S_h(\boldsymbol z),\boldsymbol v)$.
Linearity in the first argument of the form with
prescribed coefficients gives
\[
\begin{aligned}
 &\mathcal B_{\xi(w_h)}
 \bigl(\mathscr S_h(\boldsymbol w)-\mathscr S_h(\boldsymbol z),\boldsymbol v\bigr) =
 \bigl[
 \mathcal B_{\xi(z_h)}
 -
 \mathcal B_{\xi(w_h)}
 \bigr]\bigl(\mathscr S_h(\boldsymbol z),\boldsymbol v\bigr).
\end{aligned}
\]

Since both outputs belong to $X_h$, their difference
is an admissible test.
Choosing
\[
 \boldsymbol v=\mathscr S_h(\boldsymbol w)-\mathscr S_h(\boldsymbol z)
\]
and using coercivity \eqref{coerciv-2}, we obtain
\[
\begin{aligned}
 &\gamma
 \|\mathscr S_h(\boldsymbol w)-\mathscr S_h(\boldsymbol z)\|_X^2\\
 &\quad\le
 \mathcal B_{\xi(w_h)}
 \bigl(
 \mathscr S_h(\boldsymbol w)-\mathscr S_h(\boldsymbol z),
 \mathscr S_h(\boldsymbol w)-\mathscr S_h(\boldsymbol z)
 \bigr)\\
 &\quad=
 \bigl[
 \mathcal B_{\xi(z_h)}
 -
 \mathcal B_{\xi(w_h)}
 \bigr]
 \bigl(
 \mathscr S_h(\boldsymbol z),
 \mathscr S_h(\boldsymbol w)-\mathscr S_h(\boldsymbol z)
 \bigr).
\end{aligned}
\]
Applying \eqref{eq:hybrid-form-coefficient-dependence}
gives
\[
\begin{aligned}
 &\gamma
 \|\mathscr S_h(\boldsymbol w)-\mathscr S_h(\boldsymbol z)\|_X^2\\
 &\quad\le
 C_{\rm art}
 \max_{K\in\mathcal T_h}
 |\xi_K(w_h)-\xi_K(z_h)|
 \|\mathscr S_h(\boldsymbol z)\|_X
 \|\mathscr S_h(\boldsymbol w)-\mathscr S_h(\boldsymbol z)\|_X.
\end{aligned}
\]
This estimate includes both enriched normal-flux
terms and the artificial interface penalty.

Since $\boldsymbol w,\boldsymbol z\in\mathbb B_M$,
\eqref{eq:revision-coefficient-lipschitz} gives
\[
 \max_{K\in\mathcal T_h}
 |\xi_K(w_h)-\xi_K(z_h)|
 \le hL_M\|\boldsymbol w-\boldsymbol z\|_X.
\]
Moreover, \eqref{closed-ball} gives
$\|\mathscr S_h(\boldsymbol z)\|_X\le M$.
Substitution yields
\[
\begin{aligned}
 &\gamma
 \|\mathscr S_h(\boldsymbol w)-\mathscr S_h(\boldsymbol z)\|_X^2 \le
 C_{\rm art}hL_MM
 \|\boldsymbol w-\boldsymbol z\|_X
 \|\mathscr S_h(\boldsymbol w)-\mathscr S_h(\boldsymbol z)\|_X.
\end{aligned}
\]
If the difference of the outputs is zero, the
desired estimate is immediate.
Otherwise, dividing by
$\gamma\|\mathscr S_h(\boldsymbol w)-\mathscr S_h(\boldsymbol z)\|_X$
gives
\[
 \|\mathscr S_h(\boldsymbol w)-\mathscr S_h(\boldsymbol z)\|_X
 \le
 \frac{C_{\rm art}hL_MM}{\gamma}
 \|\boldsymbol w-\boldsymbol z\|_X.
\]
Thus \eqref{eq:uniqueness-condition} makes
$\mathscr S_h$ a contraction on the invariant
closed ball $\mathbb B_M$.

Existence of a fixed point has already been proved.
If $\boldsymbol w,\boldsymbol z\in\mathbb B_M$
are fixed points, the contraction estimate gives
\[
 \|\boldsymbol w-\boldsymbol z\|_X
 \le
 \frac{C_{\rm art}hL_MM}{\gamma}
 \|\boldsymbol w-\boldsymbol z\|_X.
\]
Since the factor is strictly less than one,
$\boldsymbol w=\boldsymbol z$.
Finally, every solution of the nonlinear hybrid
two-scale problem belongs to $\mathbb B_M$ by
\eqref{eq:revision-stability} and is a fixed point
of $\mathscr S_h$.
Thus uniqueness holds in the whole space $X_h$.
\end{proof}

\begin{remark}
Condition \eqref{eq:uniqueness-condition} is sufficient.
For fixed $\varepsilon>0$, physical data and method
parameters, and a uniformly shape-regular mesh family
with $\sigma_0>C_E$ uniformly in $h$, the constants are independent of $h$, but the estimates
are not uniform as $\varepsilon\to0$. Consequently, the condition
holds for sufficiently small $h$.
Under the same condition, Banach's fixed-point
theorem \cite[Theorem~5.1-2]{kreyszig:1978} guarantees convergence of
\[
 \boldsymbol u_h^{n+1}=\mathscr S_h(\boldsymbol u_h^n),
 \qquad \boldsymbol u_h^0\in\mathbb B_M,
\]
to the unique discrete solution.
This statement concerns the fixed-point iteration
with auxiliary linear problems solved exactly.
The condition is not claimed to be necessary
or to hold for the reported numerical experiments.
\end{remark}

\subsection{Consistency and a priori error estimate}

We establish consistency and a first-order a priori error
estimate in the physical hybrid energy norm, assuming
$\sigma_0>C_E$. The estimates apply to any discrete solution,
without requiring uniqueness, under the regularity assumptions
stated below.

\begin{lemma}[Consistency]
\label{lem:ph1-physical-consistency}
Let $u\in H^2(\Omega)\cap H^1_0(\Omega)$ solve
\eqref{eq:model_problem}, and set
$\boldsymbol u=(u,u|_{\mathcal E_h},0)$.
Then
\begin{equation}\label{eq:physical-consistency}
 \mathcal B_0(\boldsymbol u,\boldsymbol v)
 =F(\boldsymbol v)
 \qquad\forall\boldsymbol v\in X_h.
\end{equation}
The form is evaluated at the sufficiently regular
exact triple $\boldsymbol u$, which need not belong
to $X_h$. If the coefficient formula is extended to $u$
using the full strong residual
$R_K(u)=-\varepsilon\Delta u+
\boldsymbol b\cdot\boldsymbol{\nabla}u+cu-f$,
then $\mathcal D(\boldsymbol u;\boldsymbol v)=0$,
so the exact triple also satisfies the nonlinear formulation.
\end{lemma}

\begin{proof}
The enriched field of $\boldsymbol u$ is $u$, and
$j_K(\boldsymbol u)=0$ because its primal and trace
components coincide on each element boundary.
For $\boldsymbol v=(v_h,\mu_h,v_B)\in X_h$,
test the differential equation with $v_E=v_h+v_B$
on each element. Integration by parts and
$v_B|_{\partial K}=0$ give
\[
 \sum_K\left[
 \varepsilon(\boldsymbol{\nabla}u,\boldsymbol{\nabla}v_E)_K
 +(\boldsymbol b\cdot\boldsymbol{\nabla}u+cu,v_E)_K
 \right]
 -\varepsilon\sum_K
 \langle\partial_{n_K}u,v_h\rangle_{\partial K}
 =F(\boldsymbol v).
\]
In \eqref{eq:physical_hybrid_form}, the symmetric
flux term, penalty and upwind terms containing
$j_K(\boldsymbol u)$ vanish. Consequently,
\[
 \mathcal B_0(\boldsymbol u,\boldsymbol v)
 =F(\boldsymbol v)+\varepsilon\sum_K
 \langle\partial_{n_K}u,\mu_h\rangle_{\partial K}.
\]
On an interior edge, $u\in H^2(\Omega)$ ensures
matching gradient traces, and the outward normals
are opposite. Since $\mu_h$ is single-valued,
\[
 \langle\partial_{n_{K^+}}u,\mu_h\rangle_e
 +\langle\partial_{n_{K^-}}u,\mu_h\rangle_e
 =\langle\partial_{n_{K^+}}u+\partial_{n_{K^-}}u,\mu_h\rangle_e
 =0.
\]
On exterior edges, $\mu_h=0$.
Thus the remaining flux sum vanishes, and
$\mathcal B_0(\boldsymbol u,\boldsymbol v)=F(\boldsymbol v)$.

This argument includes bubble tests.
For $\boldsymbol v=(0,0,v_B)$ supported in $K$,
the zero bubble trace gives
\[
 \mathcal B_0(\boldsymbol u,\boldsymbol v)
 =\varepsilon(\boldsymbol{\nabla}u,\boldsymbol{\nabla}v_B)_K
  +(\boldsymbol b\cdot\boldsymbol{\nabla}u+cu,v_B)_K
 =(f,v_B)_K.
\]
The derivative $\partial_{n_K}v_B$ is retained in
the formulation, but its interface contribution
vanishes here because it is multiplied by
$j_K(\boldsymbol u)=0$.

To evaluate the nonlinear operator at the exact
solution, extend \eqref{eq:primal_residual} using
the full strong residual,
\[
 R_K(u):=-\varepsilon\Delta u
 +\boldsymbol b\cdot\boldsymbol{\nabla}u+cu-f=0.
\]
The simplification $\Delta w_h=0$ applies only to
the discrete affine primal and is not used for $u$.
The coefficient formula \eqref{eq:revision-dd},
with this residual and $\tau_R>0$, therefore gives
\[
 \xi_K(u)
 =C_\mu\mu_K
 \frac{\|R_K(u)\|_K}
      {\|\boldsymbol{\nabla}u\|_K+\tau_R}
 =0.
\]
Hence every term in \eqref{eq:nonlinear_dd_operator},
including the enriched interface terms, vanishes:
\[
 \mathcal D(\boldsymbol u;\boldsymbol v)=0.
\]
Combining this equality with the physical identity yields
\[
 \mathcal B_0(\boldsymbol u,\boldsymbol v)
 +\mathcal D(\boldsymbol u;\boldsymbol v)
 =F(\boldsymbol v)
 \qquad\forall\boldsymbol v\in X_h.
\]
Thus, the method is consistent under the full-residual
extension to the exact solution.
\end{proof}

We now combine consistency, interpolation estimates and
\eqref{eq:artificial-diffusion-bound} to prove a first-order
a priori error estimate in the physical hybrid energy norm.

\begin{theorem}[First-order convergence in the physical hybrid energy norm]
\label{thm:ph1-physical-energy-error}
Under the preceding assumptions, fix $\varepsilon>0$ and $\tau_R>0$.
Let
$u\in H^2(\Omega)\cap H^1_0(\Omega)$ solve
\eqref{eq:model_problem}, set
$\boldsymbol u=(u,u|_{\mathcal E_h},0)$, and let
$\boldsymbol u_h\in X_h$ be any solution of
\eqref{eq:nonlinear_hybrid_problem}. Then
\begin{equation}\label{eq:physical-energy-error-estimate}
 \|\boldsymbol u-\boldsymbol u_h\|_{E,0}
 \le\mathfrak C h\|u\|_{H^2(\Omega)},
\end{equation}
where the energy expression
\eqref{eq:ph1-physical-energy} is also evaluated
on the exact and error triples.
The constant $\mathfrak C$ is independent of $h$,
but may depend on $C_\mu$, $C_{\mathrm{geo}}$,
the fixed physical coefficients, the source,
$\tau_R>0$, the penalty parameter, the domain
and the uniform mesh shape regularity.
\end{theorem}

\begin{proof}
Let $I_hu$ be the continuous piecewise affine nodal
interpolant and introduce
\[
 \boldsymbol u_I=(I_hu,(I_hu)|_{\mathcal E_h},0),
 \qquad \boldsymbol\eta=\boldsymbol u-\boldsymbol u_I,
 \qquad \boldsymbol\phi=\boldsymbol u_I-\boldsymbol u_h.
\]
Thus $\boldsymbol u-\boldsymbol u_h
=\boldsymbol\eta+\boldsymbol\phi$ and
$\boldsymbol\phi\in X_h$.
Writing $\eta=u-I_hu$, we have
$\boldsymbol\eta=(\eta,\eta|_{\mathcal E_h},0)$ and
$j_K(\boldsymbol\eta)=j_K(\boldsymbol u_I)=0$.

Subtracting the discrete equation from the physical
consistency identity \eqref{eq:physical-consistency}
gives
\begin{eqnarray}
 \mathcal B_0(\boldsymbol\phi,\boldsymbol v)
 +d_{\xi(u_h)}(\boldsymbol\phi,\boldsymbol v)
 &=&-\mathcal B_0(\boldsymbol\eta,\boldsymbol v)
 +d_{\xi(u_h)}(\boldsymbol u_I,\boldsymbol v),
 \quad\boldsymbol v\in X_h.
 \label{eq:ph1-error-identity}
\end{eqnarray}
All artificial coefficients remain evaluated at the
discrete resolved primal $u_h$ throughout the error decomposition.
Taking $\boldsymbol v=\boldsymbol\phi$, the coercivity
of the physical form $\mathcal B_0$, obtained from
\eqref{eq:revision-coercivity}, together with
\eqref{eq:artificial-nonnegativity}, yields
\begin{equation}\label{eq:physical-energy-error-reduction}
 \alpha_*\|\boldsymbol\phi\|_{E,0}^2
 \le|\mathcal B_0(\boldsymbol\eta,\boldsymbol\phi)|
 +|d_{\xi(u_h)}(\boldsymbol u_I,\boldsymbol\phi)|.
\end{equation}

Standard interpolation estimates give
\[
 \|\eta\|_\Omega\le\mathfrak C h^2|u|_{H^2(\Omega)},
 \qquad
 \|\boldsymbol{\nabla}_h\eta\|_\Omega
 \le\mathfrak C h|u|_{H^2(\Omega)}.
\]
For the normal flux, the continuous trace inequality
and $h_e\le h_K$ imply
\[
 \sum_{e\subset\partial K}h_e\|\partial_{n_K}\eta\|_e^2
 \le h_K\|\boldsymbol{\nabla}\eta\|_{\partial K}^2
 \le\mathfrak C\left[
 \|\boldsymbol{\nabla}\eta\|_K^2
 +h_K^2|\eta|_{H^2(K)}^2\right].
\]
Since $I_hu$ is affine,
$|\eta|_{H^2(K)}=|u|_{H^2(K)}$.
Local interpolation and summation therefore give
\begin{equation}\label{eq:interpolation-normal-flux}
 \left(\sum_{K,e}h_e\|\partial_{n_K}\eta\|_e^2\right)^{1/2}
 \le\mathfrak C h|u|_{H^2(\Omega)}.
\end{equation}

The enriched field of $\boldsymbol\phi$ is $I_hu-u_E$.
Since $j_K(\boldsymbol\eta)=0$, the physical term is
\begin{eqnarray*}
 \mathcal B_0(\boldsymbol\eta,\boldsymbol\phi)
 &=&\varepsilon
 (\boldsymbol{\nabla}_h\eta,
  \boldsymbol{\nabla}_h(I_hu-u_E))_\Omega
 +(\boldsymbol b\cdot\boldsymbol{\nabla}_h\eta+c\eta,
   I_hu-u_E)_\Omega - \varepsilon\sum_{K,e}
 \langle\partial_{n_K}\eta,j_K(\boldsymbol\phi)\rangle_e.
\end{eqnarray*}
Cauchy--Schwarz, discrete Poincaré,
\eqref{eq:revision-norm-comparison} and the physical
energy definition yield
\begin{eqnarray*}
 |\mathcal B_0(\boldsymbol\eta,\boldsymbol\phi)|
 &\le&\left[
 \sqrt{\varepsilon}\,
 \|\boldsymbol{\nabla}_h\eta\|_\Omega
 +\frac{C_P}{\sqrt{\varepsilon m_\sigma}}
 \left(
 \|\boldsymbol b\|_{L^\infty(\Omega)}
 \|\boldsymbol{\nabla}_h\eta\|_\Omega
 +\|c\|_{L^\infty(\Omega)}\|\eta\|_\Omega
 \right)\right.\\
 &&\left.{}+
 \sqrt{\frac{\varepsilon}{\sigma_0}}
 \left(\sum_{K,e}h_e\|\partial_{n_K}\eta\|_e^2\right)^{1/2}
 \right]\|\boldsymbol\phi\|_{E,0}.
\end{eqnarray*}
The interpolation estimates and
\eqref{eq:interpolation-normal-flux} consequently imply
\begin{equation}\label{eq:ph1-physical-interpolation-bound}
 |\mathcal B_0(\boldsymbol\eta,\boldsymbol\phi)|
 \le\mathfrak C h\|u\|_{H^2(\Omega)}
       \|\boldsymbol\phi\|_{E,0}.
\end{equation}

For the artificial contribution,
$j_K(\boldsymbol u_I)=0$ gives
\begin{eqnarray*}
 d_{\xi(u_h)}(\boldsymbol u_I,\boldsymbol\phi)
 &=&\sum_K\xi_K(u_h)
 (\boldsymbol{\nabla}I_hu,
  \boldsymbol{\nabla}(I_hu-u_E))_K
 -\sum_{K,e}\xi_K(u_h)
 \langle\partial_{n_K}I_hu,j_K(\boldsymbol\phi)\rangle_e.
\end{eqnarray*}
Using Cauchy--Schwarz, the enriched normal-flux
estimate \eqref{eq:revision-enriched-flux} applied
to $I_hu$, we obtain
\[
 |d_{\xi(u_h)}(\boldsymbol u_I,\boldsymbol\phi)|
 \le\frac{\max_K\xi_K(u_h)}{\sqrt{\varepsilon}}
 \left(1+\sqrt{\frac{C_E}{\sigma_0}}\right)
 \|\boldsymbol{\nabla}I_hu\|_\Omega
 \|\boldsymbol\phi\|_{E,0}.
\]
By \eqref{eq:artificial-diffusion-bound},
$\max_K\xi_K(u_h)\le\mathfrak C h$.
Moreover, interpolation gives
$\|\boldsymbol{\nabla}I_hu\|_\Omega
\le\mathfrak C\|u\|_{H^2(\Omega)}$. Hence
\begin{equation}\label{eq:ph1-artificial-interpolation-bound}
 |d_{\xi(u_h)}(\boldsymbol u_I,\boldsymbol\phi)|
 \le\mathfrak C h\|u\|_{H^2(\Omega)}
       \|\boldsymbol\phi\|_{E,0}.
\end{equation}
The enriched normal fluxes, including the bubble
derivatives, remain in the coercivity and nonnegativity
estimates. The simplifications on the right-hand side
follow only from the zero primal--trace differences
of $\boldsymbol\eta$ and $\boldsymbol u_I$.

Combining \eqref{eq:physical-energy-error-reduction},
\eqref{eq:ph1-physical-interpolation-bound} and
\eqref{eq:ph1-artificial-interpolation-bound}, and
dividing when $\|\boldsymbol\phi\|_{E,0}\ne0$, gives
\[
 \|\boldsymbol\phi\|_{E,0}
 \le\mathfrak C h\|u\|_{H^2(\Omega)}.
\]
The estimate is immediate if the norm is zero.
Finally, $j_K(\boldsymbol\eta)=0$ and interpolation yield
\[
 \|\boldsymbol\eta\|_{E,0}^2
 =\varepsilon\|\boldsymbol{\nabla}_h\eta\|_\Omega^2
  +\|\rho^{1/2}\eta\|_\Omega^2
 \le\mathfrak C h^2\|u\|_{H^2(\Omega)}^2.
\]
The triangle inequality now gives
\[
 \|\boldsymbol u-\boldsymbol u_h\|_{E,0}
 \le\|\boldsymbol\eta\|_{E,0}
    +\|\boldsymbol\phi\|_{E,0}
 \le\mathfrak C h\|u\|_{H^2(\Omega)},
\]
which proves \eqref{eq:physical-energy-error-estimate}.
\end{proof}

\section{Local condensation and nonlinear solution}

At each auxiliary linear solve, the artificial-diffusion
coefficients are evaluated at the prescribed resolved
primal and held unchanged during assembly and solution.
Local elimination of the primal and bubble unknowns
leaves a global system for the continuous hybrid trace.

For an element $K$, define
\[
 L_K(w,v):=(a_K\boldsymbol{\nabla}w,\boldsymbol{\nabla}v)_K
          +(\boldsymbol b\cdot\boldsymbol{\nabla}w+cw,v)_K.
\]
Using test functions for rows and trial functions
for columns, the unrestricted element contribution is
\begin{equation}\label{eq:local-full-system}
 \begin{pmatrix}
 A_{hh}&B_{hb}&B_{h\lambda}\\
 C_{bh}&D_{bb}&B_{b\lambda}\\
 C_{\lambda h}&C_{\lambda b}&D_{\lambda\lambda}
 \end{pmatrix}
 \begin{pmatrix}\mathbf u_K\\\beta_K\\\boldsymbol\Lambda_K\end{pmatrix}
 =
 \begin{pmatrix}F_h\\F_b\\0\end{pmatrix}.
\end{equation}
The unknowns are the three primal coefficients
$\mathbf u_K$, the bubble coefficient $\beta_K$
and the three vertex trace values $\boldsymbol\Lambda_K$.
Only trace degrees of freedom are shared globally.
The primal and bubble equations are local after imposing
the essential constraints. The trace row in
\eqref{eq:local-full-system} and in the restricted system below
is understood after assembly at the free global trace nodes.

For $P_1$, the element-interior cross diffusion
between primal and bubble vanishes by
\eqref{eq:affine-bubble-orthogonality}.
Their convection, reaction and enriched interface
couplings remain, and the mixed blocks are
\begin{eqnarray*}
 B_{hb}(w_B,v_h)
 &=&L_K(w_B,v_h)
 -\sum_{e\subset\partial K}
 \langle a_K\partial_{n_K}w_B,v_h\rangle_e,\\
 C_{bh}(w_h,v_B)
 &=&L_K(w_h,v_B)
 -\sum_{e\subset\partial K}
 \langle a_K\partial_{n_K}v_B,w_h\rangle_e,\\
 B_{b\lambda}(\lambda,v_B)
 &=&\sum_{e\subset\partial K}
 \langle a_K\partial_{n_K}v_B,\lambda\rangle_e,\\
 C_{\lambda b}(w_B,\mu)
 &=&\sum_{e\subset\partial K}
 \langle a_K\partial_{n_K}w_B,\mu\rangle_e.
\end{eqnarray*}
Thus the normal derivatives of the bubbles are
retained before condensation.

Essential primal constraints are incorporated by writing
\[
 \mathbf u_K=\mathbf d_K+P_K\widehat{\mathbf u}_K,
\]
where $\mathbf d_K$ contains the prescribed values
at boundary vertices and zero at free vertices,
while $P_K$ injects the free primal coefficients
into the local nodal vector.
Primal test vectors have the form
$P_K\widehat{\mathbf v}_K$.
Substitution in \eqref{eq:local-full-system} gives
\begin{equation}\label{eq:local-restricted-system}
 \begin{pmatrix}
 P_K^TA_{hh}P_K&P_K^TB_{hb}&P_K^TB_{h\lambda}\\
 C_{bh}P_K&D_{bb}&B_{b\lambda}\\
 C_{\lambda h}P_K&C_{\lambda b}&D_{\lambda\lambda}
 \end{pmatrix}
 \begin{pmatrix}\widehat{\mathbf u}_K\\\beta_K\\\boldsymbol\Lambda_K\end{pmatrix}
 =
 \begin{pmatrix}
 P_K^T(F_h-A_{hh}\mathbf d_K)\\
 F_b-C_{bh}\mathbf d_K\\
 -C_{\lambda h}\mathbf d_K
 \end{pmatrix}.
\end{equation}
Boundary trace values are prescribed in the assembled
trace system using the same nodal data.
All matrices are evaluated at the full prescribed
input primal, including its boundary values.

Below, the block names refer to the restricted
matrices in \eqref{eq:local-restricted-system},
and $F_h,F_b,F_\lambda$ denote its three load blocks.
In particular, $F_\lambda$ need not vanish.

Since there is one bubble basis function, $D_{bb}$
is a scalar. Integration by parts and the zero
bubble trace give
\[
 D_{bb}=a_K\|\boldsymbol{\nabla}b_K\|_K^2
        +\|\rho^{1/2}b_K\|_K^2>0.
\]
Eliminating the bubble produces
\begin{eqnarray}
 \widetilde A
 &=&A_{hh}-B_{hb}D_{bb}^{-1}C_{bh},
 \qquad
 \widetilde B=B_{h\lambda}-B_{hb}D_{bb}^{-1}B_{b\lambda},
 \nonumber\\
 \widetilde C
 &=&C_{\lambda h}-C_{\lambda b}D_{bb}^{-1}C_{bh},
 \qquad
 \widetilde D=D_{\lambda\lambda}
             -C_{\lambda b}D_{bb}^{-1}B_{b\lambda},
 \nonumber\\
 \widetilde F_h
 &=&F_h-B_{hb}D_{bb}^{-1}F_b,
 \qquad
 \widetilde F_\lambda=F_\lambda-C_{\lambda b}D_{bb}^{-1}F_b.
 \label{eq:bubble-condensed-blocks}
\end{eqnarray}
Coercivity on admissible triples supported on $K$
with zero hybrid trace ensures invertibility of
the joint primal--bubble block.
Since $D_{bb}>0$, its Schur complement
$\widetilde A$ is invertible whenever free primal
unknowns are present.
Their elimination gives
\begin{equation}\label{eq:local-trace-schur}
 S_K=\widetilde D-\widetilde C\widetilde A^{-1}\widetilde B,
 \qquad
 g_K=\widetilde F_\lambda
     -\widetilde C\widetilde A^{-1}\widetilde F_h.
\end{equation}
These contributions are assembled at shared trace
vertices. Prescribed trace columns are moved to the
right-hand side, and only free trace coefficients
are solved globally.
If an element has no free primal coefficient,
bubble elimination directly gives
$S_K=\widetilde D$ and $g_K=\widetilde F_\lambda$.

After the global trace solve, local recovery gives
\begin{eqnarray}
 \widehat{\mathbf u}_K
 &=&\widetilde A^{-1}
       (\widetilde F_h-\widetilde B\boldsymbol\Lambda_K),
 \nonumber\\
 \beta_K
 &=&D_{bb}^{-1}
       (F_b-C_{bh}\widehat{\mathbf u}_K
             -B_{b\lambda}\boldsymbol\Lambda_K),
 \qquad
 \mathbf u_K=\mathbf d_K+P_K\widehat{\mathbf u}_K.
 \label{eq:local-field-recovery}
\end{eqnarray}
The first equation is omitted when no free primal
unknowns are present.
The inverse notation represents local linear solves.
Dirichlet values are incorporated before condensation;
no nodal overwrite follows recovery.

For homogeneous data, this procedure applied to an
input $\boldsymbol w\in X_h$ produces
$\mathscr S_h(\boldsymbol w)$.
The recovered resolved primal supplies the coefficients
for the next auxiliary solve.
For nonhomogeneous data, the prescribed primal and
trace values enter the right-hand sides as above,
and coefficient evaluation uses the full recovered primal.

Initialization and stopping criteria
are specified with the numerical experiments.
Existence alone does not guarantee convergence
of the nonlinear iteration; condition in Eq.~\eqref{eq:uniqueness-condition} guarantees convergence
of the exact fixed-point iteration.

\section{Numerical experiments}\label{sec:numerical-assessment}

\subsection{Parameters, iteration and error measurement}

All computations use a discontinuous $P_1$ resolved field,
one cubic bubble per triangle and a continuous $P_1$ trace.
We set $C_\mu=0.5$, $\sigma_0=36$ and $\tau_R=10^{-5}$, and choose
\begin{equation}\label{eq:numerical-length-choice}
 \mu_K=
 \begin{cases}
 \sqrt{|K|}, & \text{smooth problem},\\
 \tfrac32\sqrt{|K|}, & \text{outflow-layer problem}.
 \end{cases}
\end{equation}
The penalty parameter satisfies $\sigma_0>C_E$
on the meshes used here; see
Appendix~\ref{app:enriched-flux-constant}. For problems with layers, the length scale $\mu_K$
is increased by $50\%$ to strengthen the artificial diffusion.

The iteration starts from
$\xi_K^0=0.5\sqrt{|K|}\,|\boldsymbol b|$,
where $|\boldsymbol b|$ is the Euclidean norm
of the velocity field.  Dirichlet data are imposed on the resolved primal and the hybrid trace before local condensation, consistently with \eqref{eq:primal-dirichlet-space} and \eqref{eq:trace-dirichlet-space}. 

Solving the linear problem with coefficients $\xi_K^n$, we obtain the resolved primal solution $u_h^n$. The artificial-diffusion coefficients are then updated by
\begin{equation}\label{eq:numerical-update}
 \xi_K^{n+1}=\xi_K(u_h^n).
\end{equation}
The updated coefficients $\xi_K^{n+1}$ are used in the element-interior and interface terms of the next linear problem. Computations stop at the first update for which
\begin{equation}\label{eq:numerical-primal-stop}
 \frac{\max_{K,i}|u_{h,K,i}^{n+1}-u_{h,K,i}^{n}|}
 {\max_{K,i}|u_{h,K,i}^{n+1}|}<10^{-4},
\end{equation}
or after $N_{\max}=100$ updates.
If the denominator vanishes, the ratio is defined as zero
when the numerator is zero and as infinity otherwise. The initial solve is followed by one solve per update,
giving $N_{\rm it}+1$ linear solves.

The $L^2$ and full broken $H^1$ errors are measured
for the resolved primal $u_h$. The physical hybrid energy error is evaluated for the difference between the exact triple $\boldsymbol u=(u,u|_{\mathcal E_h},0)$ and the discrete triple $\boldsymbol u_h=(u_h,\lambda_h,u_B)$, that is,
\begin{eqnarray*}
 \|\boldsymbol u-\boldsymbol u_h\|_{E,0}^{2}
 &=&\varepsilon\sum_K
 \|\boldsymbol{\nabla}(u-u_E)\|_K^{2}
 +\|\rho^{1/2}(u-u_E)\|_\Omega^{2}\nonumber\\
 &&{}+\sigma_0\varepsilon\sum_{K,e}h_e^{-1}
 \|u_h-\lambda_h\|_e^{2}
 +\frac12\sum_{K,e}
 \bigl\||q_K|^{1/2}(u_h-\lambda_h)\bigr\|_e^{2},
\end{eqnarray*}
where $u_E=u_h+u_B$, with both $u_h$ and $u_B$
recovered locally after solving the global trace system.

Assembly and residual evaluation use an $8\times8$
Gauss--Legendre rule mapped to each triangle through
the Duffy transformation
\cite[Section~2.1]{lyness-cools:1994}.
Edge integrals use a three-point Gauss--Legendre rule.
Smooth-solution errors use a $16\times16$ Duffy rule;
the layer-error integration is described below.

\subsection{Smooth manufactured solution on two mesh families}
We consider the convection--diffusion--reaction problem on
$\Omega=(0,1)^2$, with $\varepsilon=10^{-4}$,
$\boldsymbol b=(1,1)$, $c=1$ and homogeneous Dirichlet data.
The source term is chosen so that the exact solution is
$$u(x,y)=\sin(\pi x)\sin(\pi y).$$
Accordingly,
$$f(x,y)=(1+2\varepsilon\pi^2)\sin(\pi x)\sin(\pi y)
+\pi\cos(\pi x)\sin(\pi y)+\pi\sin(\pi x)\cos(\pi y).$$
We use two families of triangular meshes: structured meshes obtained by splitting each Cartesian square along the diagonal from its lower-left to its upper-right vertex, and unstructured meshes. Both families have refinement levels corresponding to $n=8,16,32,64$. The maximum element diameter is used to calculate the convergence rates in both families. Representative meshes at level $n=16$ are shown in Figure~\ref{fig:mesh-families}.
\begin{figure}[htbp]
 \centering\includegraphics[width=\textwidth]{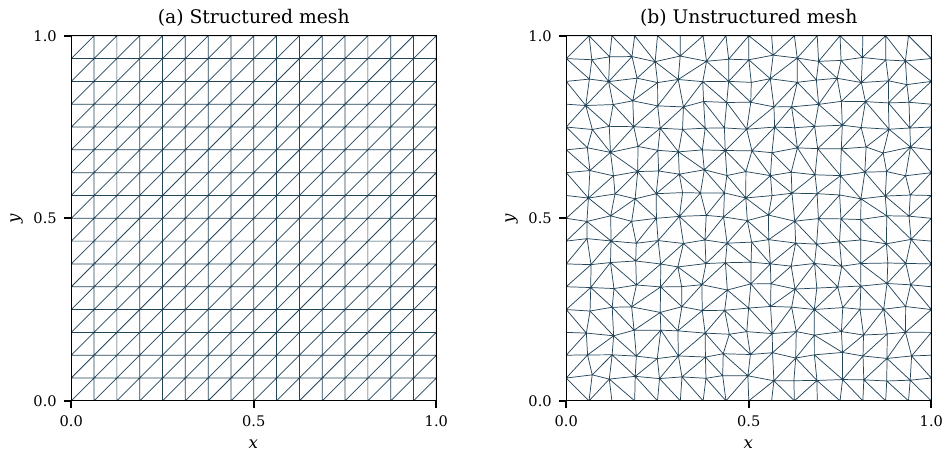}
 \caption{The two mesh families at level $n=16$. Each mesh contains $512$ triangles.}
 \label{fig:mesh-families}
\end{figure}

Tables~\ref{tab:convergence-structured} and \ref{tab:convergence-unstructured} show $L^2$ rates close to two and broken $H^1$ rates close to one on the finer levels. The physical energy rates between the two finest levels are approximately $1.39$ and $1.43$ for the structured and unstructured meshes, respectively. Figure~\ref{fig:smooth-convergence} illustrates the error decay for both mesh families.

\begin{table}[htbp]
\centering
\caption{Smooth solution on the structured meshes. $N_{\rm it}$ is the number of nonlinear iterations.}
\label{tab:convergence-structured}
\setlength{\tabcolsep}{3pt}
\begin{tabular}{lllllllll}
\toprule
$n$ & $h_{\max}$ & $\|u-u_h\|_{\Omega}$ & Rate & Broken $H^1$ & Rate & Energy & Rate & $N_{\rm it}$\\
\midrule
8 & $1.768\times10^{-1}$ & $2.848\times10^{-2}$ & -- & $5.780\times10^{-1}$ & -- & $2.895\times10^{-2}$ & -- & 25\\
16 & $8.839\times10^{-2}$ & $7.141\times10^{-3}$ & 2.00 & $2.644\times10^{-1}$ & 1.13 & $8.160\times10^{-3}$ & 1.83 & 29\\
32 & $4.419\times10^{-2}$ & $1.819\times10^{-3}$ & 1.97 & $1.237\times10^{-1}$ & 1.10 & $2.613\times10^{-3}$ & 1.64 & 24\\
64 & $2.210\times10^{-2}$ & $4.613\times10^{-4}$ & 1.98 & $5.898\times10^{-2}$ & 1.07 & $9.970\times10^{-4}$ & 1.39 & 24\\
\bottomrule
\end{tabular}
\end{table}

\begin{table}[htbp]
\centering
\caption{Smooth solution on the unstructured meshes. $N_{\rm it}$ is the number of nonlinear iterations.}
\label{tab:convergence-unstructured}
\setlength{\tabcolsep}{3pt}
\begin{tabular}{llllllllr}
\toprule
$n$ & $h_{\max}$ & $\|u-u_h\|_{\Omega}$ & Rate & Broken $H^1$ & Rate & Energy & Rate & $N_{\rm it}$\\
\midrule
8 & $1.957\times10^{-1}$ & $3.452\times10^{-2}$ & -- & $6.032\times10^{-1}$ & -- & $3.540\times10^{-2}$ & -- & 69\\
16 & $1.028\times10^{-1}$ & $7.884\times10^{-3}$ & 2.29 & $2.696\times10^{-1}$ & 1.25 & $1.110\times10^{-2}$ & 1.80 & 84\\
32 & $5.094\times10^{-2}$ & $1.951\times10^{-3}$ & 1.99 & $1.223\times10^{-1}$ & 1.13 & $4.443\times10^{-3}$ & 1.30 & 38\\
64 & $2.657\times10^{-2}$ & $4.530\times10^{-4}$ & 2.24 & $5.634\times10^{-2}$ & 1.19 & $1.748\times10^{-3}$ & 1.43 & 22\\
\bottomrule
\end{tabular}
\end{table}

\begin{figure}[htbp]
 \centering\includegraphics[width=\textwidth]{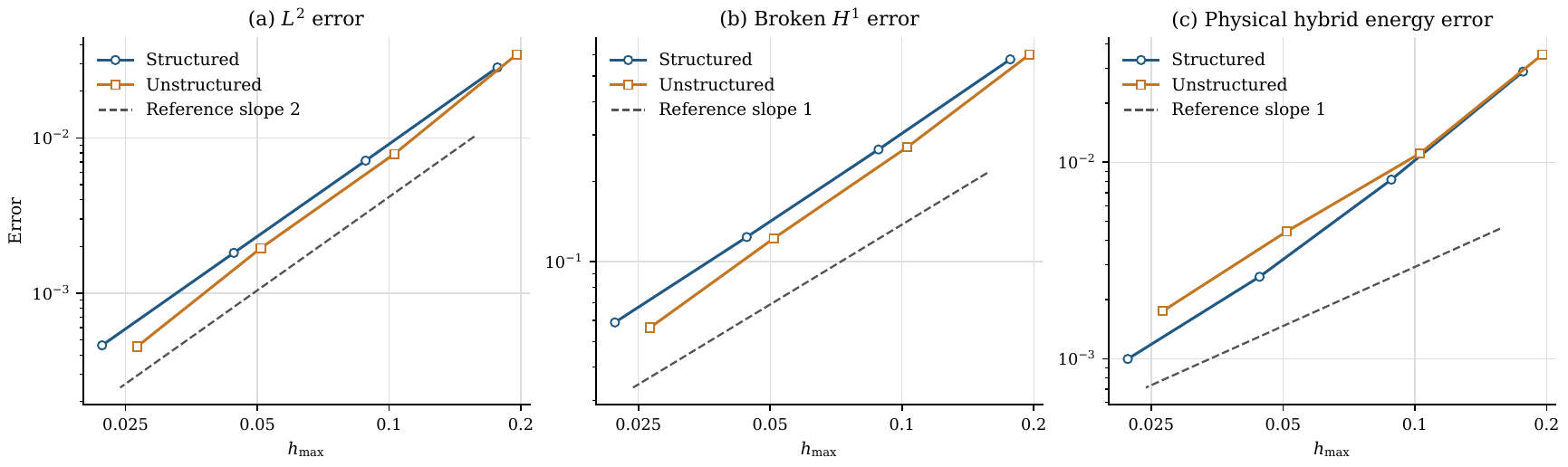}
 \caption{Smooth-problem errors on the two mesh families. Dashed segments indicate reference slopes.}
 \label{fig:smooth-convergence}
\end{figure}
 
\subsection{Manufactured outflow layer}
We consider a problem with an exact solution on $\Omega=(0,1)^2$, with homogeneous Dirichlet data, $\varepsilon=10^{-4}$, $\boldsymbol b=(1,0)$ and $c=0$. Define
\begin{equation}\label{eq:manufactured-q}
 q_\varepsilon(t)=t-\frac{\exp((t-1)/\varepsilon)-\exp(-1/\varepsilon)}{1-\exp(-1/\varepsilon)}.
\end{equation}
The exact solution and source are
\begin{eqnarray*}
 u(x,y)&=&q_\varepsilon(x)\sin(\pi y),\qquad
 f(x,y)=[1+\varepsilon\pi^2q_\varepsilon(x)]\sin(\pi y).
\end{eqnarray*}
The computations use the structured and unstructured $40\times40$ meshes, with $3200$ triangles in each case, from the same families used in the convergence study. All parameters and the stopping criterion are identical in both runs. Errors are evaluated independently by subdividing the integration region near the exponential layer and applying Gauss--Legendre quadrature with 12 and 16 points per direction in each subregion. Agreement between the two evaluations is checked; these subdivisions affect only error integration, leaving the finite element mesh unchanged.

Table~\ref{tab:layer-results} reports the errors and primal extrema. Both runs satisfy the primal stopping rule. The errors are close: the unstructured mesh gives a slightly smaller $L^2$ error, while the broken $H^1$ and physical energy errors differ by less than $0.1\%$. The large absolute broken $H^1$ errors reflect the steep exact gradient in the unresolved outflow layer.
\begin{table}[htbp]
\centering
\caption{Manufactured outflow layer on the two $40\times40$ meshes. Both runs satisfy the primal stopping rule.}
\label{tab:layer-results}
\setlength{\tabcolsep}{3pt}
\begin{tabular}{lllllrl}
\toprule
$\text{Mesh}$ & $N_{\rm it}$ & $\|u-u_h\|_{\Omega}$ & Broken $H^1$ & Energy & $\min u_h$ & $\max u_h$\\
\midrule
Structured & 41 & $6.611\times10^{-2}$ & $4.980\times10^{1}$ & $4.972\times10^{-1}$ & 0 & $9.390\times10^{-1}$\\
Unstructured & 53 & $6.501\times10^{-2}$ & $4.977\times10^{1}$ & $4.968\times10^{-1}$ & 0 & $9.594\times10^{-1}$\\
\bottomrule
\end{tabular}
\end{table}

Figures~\ref{fig:sine-layer-3d} and \ref{fig:sine-layer-unstructured-3d} compare the exact solution, the resolved primal $u_h$ and the hybrid trace $\lambda_h$ on the two meshes, with common colour and height scales. Both meshes reproduce the interior profile and display numerical smearing near the outflow. Figures~\ref{fig:sine-layer-cuts} and \ref{fig:sine-layer-unstructured-cuts} show the central and diagonal cuts and a detail near the outflow on the structured and unstructured meshes, respectively. The unstructured result retains a slightly larger amplitude near the exit, although the difference in global errors is small.

For the structured mesh, these cuts follow mesh edges and the primal restrictions from the adjacent elements are shown without averaging. For the unstructured mesh, the primal is restricted to each intersected triangle and trace values are shown only at edge crossings. The close agreement between primal and trace indicates that the outflow broadening is present in both fields.
\begin{figure}[htbp]
\centering\includegraphics[width=\textwidth]{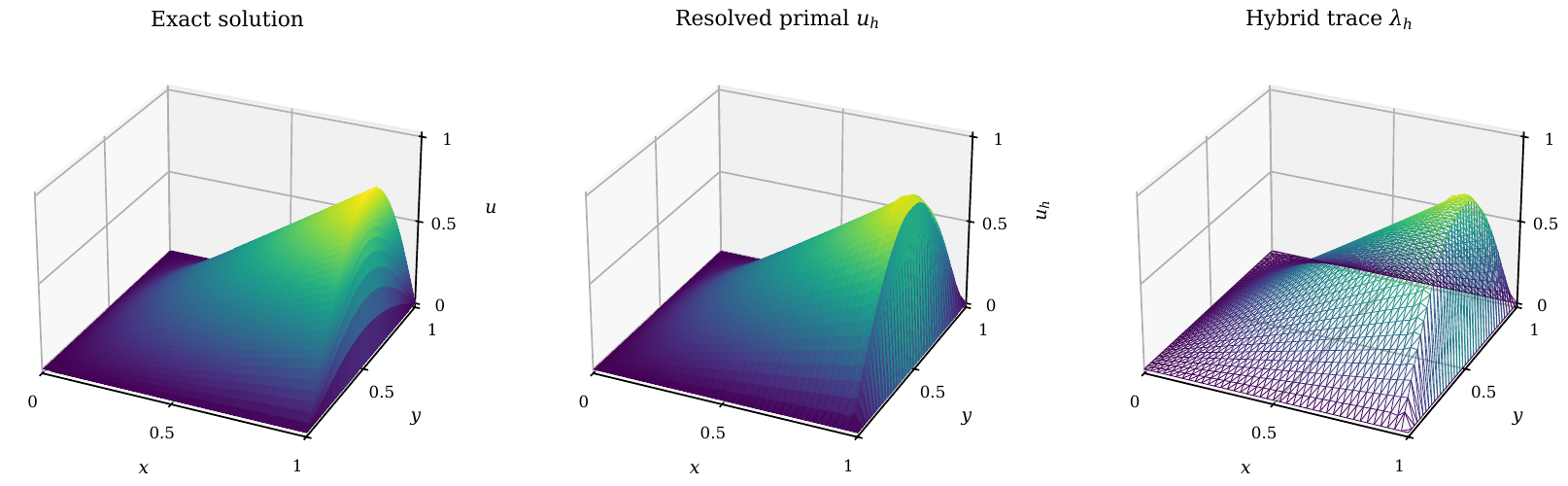}
\caption{Manufactured outflow layer on the structured mesh: exact solution, resolved primal $u_h$ and hybrid trace $\lambda_h$. The hybrid trace is shown only on the mesh edges.}
\label{fig:sine-layer-3d}
\end{figure}
\begin{figure}[htbp]
\centering\includegraphics[width=\textwidth]{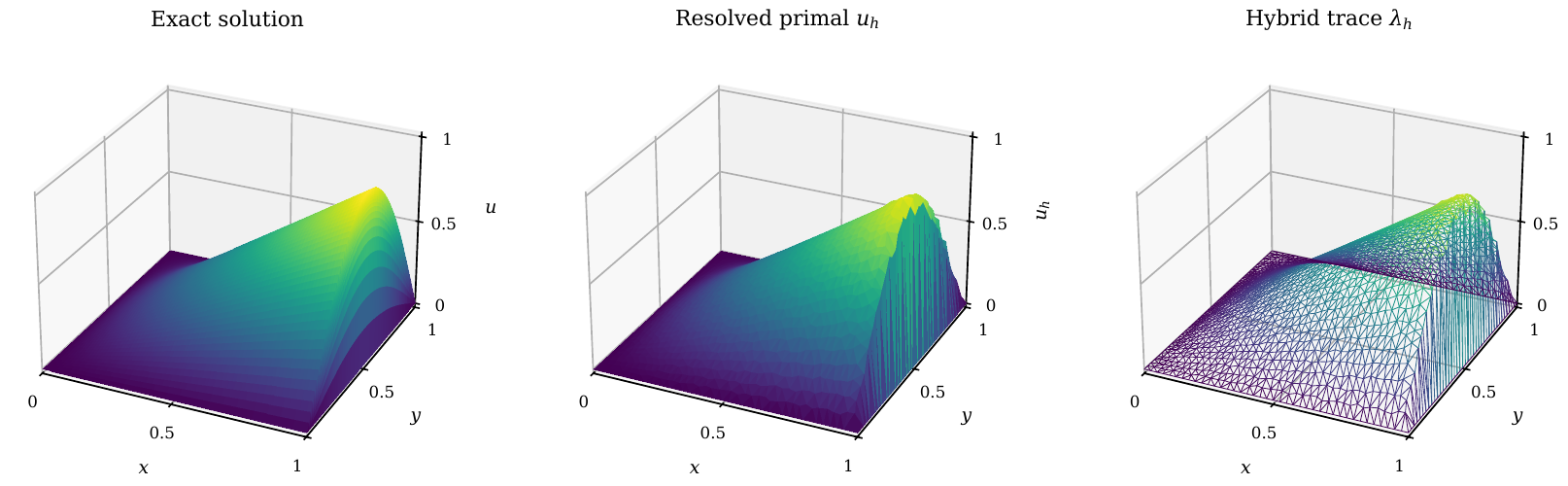}
\caption{Manufactured outflow layer on the unstructured mesh: exact solution, resolved primal $u_h$ and hybrid trace $\lambda_h$, using the same scales and viewpoint as Figure~\ref{fig:sine-layer-3d}.}
\label{fig:sine-layer-unstructured-3d}
\end{figure}
\begin{figure}[htbp]
\centering\includegraphics[width=\textwidth]{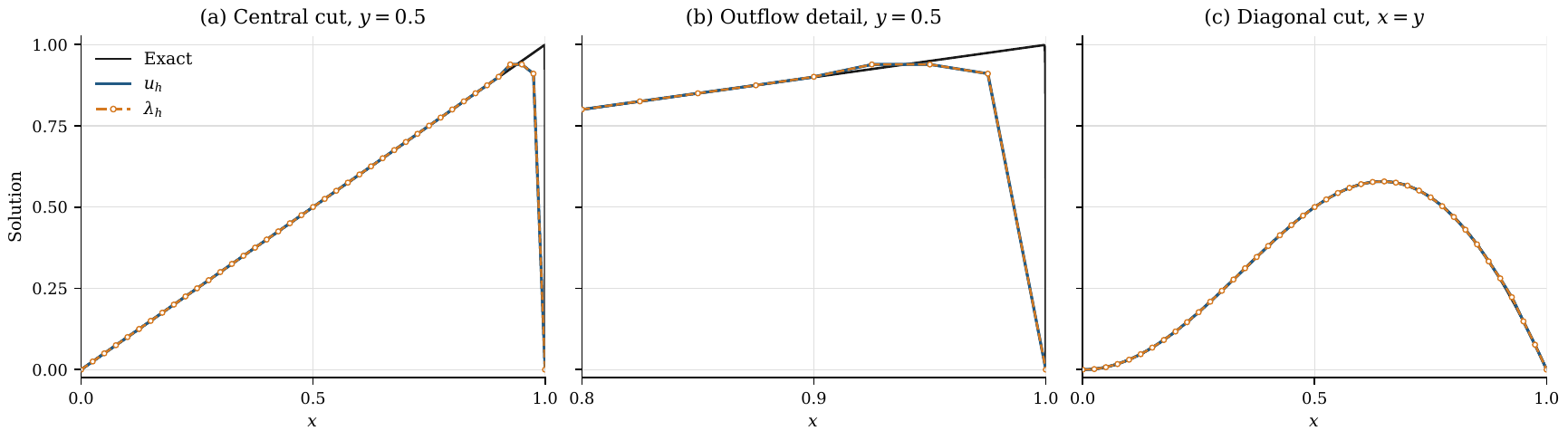}
\caption{Manufactured outflow layer on the structured mesh: central cut, outflow detail and diagonal cut comparing the exact solution, $u_h$ and $\lambda_h$.}
\label{fig:sine-layer-cuts}
\end{figure}
\begin{figure}[htbp]
\centering\includegraphics[width=\textwidth]{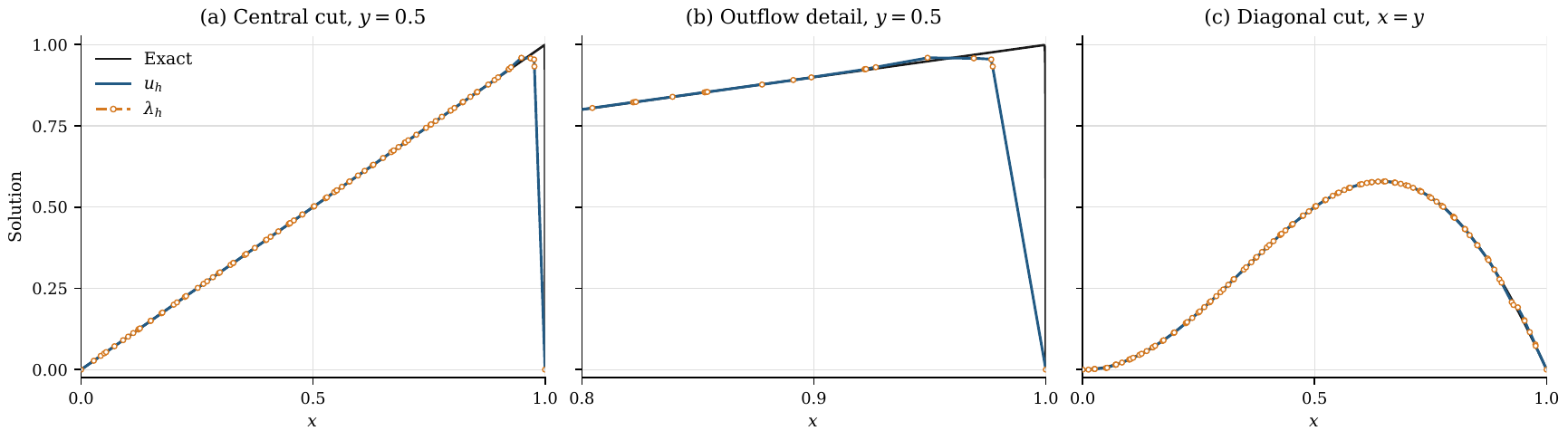}
\caption{Manufactured outflow layer on the unstructured mesh, with the same cuts and scales as Figure~\ref{fig:sine-layer-cuts}. Markers indicate trace values at edge intersections; dashed segments are used only where a mesh edge lies on the cut.}
\label{fig:sine-layer-unstructured-cuts}
\end{figure}

\FloatBarrier
\section{Conclusions}
We have presented a continuous-trace hybrid two-scale
finite element formulation with nonlinear residual-based
artificial diffusion. The formulation combines a
discontinuous affine primal, cubic element bubbles
and a continuous affine trace, retaining the bubble
contribution in the enriched normal fluxes.
Artificial diffusion acts on both approximation scales
in the element interiors and on the interfaces.
Local static condensation reduces each linear problem
to a global system for the hybrid trace.

For the nonlinear variational problem, we established
coercivity, stability, existence of discrete solutions,
uniqueness under a sufficient contraction condition,
and a first-order a priori error estimate in the
physical hybrid energy norm.

The smooth-solution experiments on structured and
unstructured meshes show $L^2$ rates approaching two
and broken $H^1$ rates approaching one. The physical hybrid energy errors decrease under mesh
refinement, with rates of approximately $1.39$ and $1.43$
between the two finest levels on the structured and
unstructured meshes, respectively, consistently with the theoretical
first-order error estimate. The manufactured outflow-layer experiment
reproduces the interior profile on both mesh families,
with numerical smearing of the unresolved layer and
small local deviations near the outflow.
The primal and hybrid trace profiles nearly coincide
along the examined cuts.

Future work will address the convergence and efficiency
of the nonlinear iteration, particularly the relation
between primal increments and coefficient fixed-point
defects. Further developments include adaptive mesh
refinement for improved layer resolution and
higher-order approximations with suitable
artificial-diffusion scaling.

\appendix
\section{Enriched normal-flux constants and penalty parameter}
\label{app:enriched-flux-constant}

We verify that the choice $\sigma_0=36$ satisfies
the sufficient coercivity condition by computing
the enriched normal-flux constant on the structured
triangles and establishing a common upper bound
on the unstructured meshes used in the experiments.
The sufficient coercivity condition is
$\sigma_0>C_E$.

For each triangle $K$, define
\begin{eqnarray}
 C_{E,K}
 &:=&
 \sup_{\substack{
 v_E\in P_1(K)\oplus\operatorname{span}\{b_K\}\\
 \|\boldsymbol{\nabla}v_E\|_K>0}}
 \frac{\displaystyle
 \sum_{e\subset\partial K}|e|
       \|\partial_{n_K}v_E\|_e^2}
 {\displaystyle
 \|\boldsymbol{\nabla}v_E\|_K^2},
 \qquad
 C_E:=\max_{K\in\mathcal T_h}C_{E,K},
 \label{eq:appendix-local-CE}
\end{eqnarray}
where $b_K=27\ell_1\ell_2\ell_3$.
Consequently,
\begin{eqnarray}
 \sum_{e\subset\partial K}
 h_e\|\partial_{n_K}v_E\|_e^2
 &\le&
 C_E\|\boldsymbol{\nabla}v_E\|_K^2,
 \qquad h_e=|e|.
 \label{eq:appendix-enriched-flux-estimate}
\end{eqnarray}

\subsection{Geometric characterization of the constant}

\begin{lemma}[Matrix characterization of the enriched normal-flux constant]
\label{lem:geometric-enriched-flux-bound}
Let $K$ be a nondegenerate triangle with area $|K|$,
edge lengths $L_i$ and outward unit normals
$\boldsymbol n_i$, with edge $i$ opposite vertex $i$.
Every function in the local enriched space can be
written as
\[
 v_E=c_0+\sum_{i=1}^3a_i\phi_i,
 \qquad
 (\phi_1,\phi_2,\phi_3)=(x,y,b_K),
 \qquad
 \boldsymbol a=(a_1,a_2,a_3)^T.
\]
The constant component $c_0$ does not contribute to the
gradient or the normal flux. Define
\begin{eqnarray}
 (G_K)_{ij}
 &:=&
 (\boldsymbol{\nabla}\phi_i,
  \boldsymbol{\nabla}\phi_j)_K,
 \qquad
 (T_K)_{ij}
 :=
 \sum_{e\subset\partial K}|e|
 \langle\partial_{n_K}\phi_i,
        \partial_{n_K}\phi_j\rangle_e,
 \quad i,j=1,2,3.
 \label{eq:appendix-reference-matrices}
\end{eqnarray}
These matrices represent the denominator and
numerator in \eqref{eq:appendix-local-CE}:
\begin{eqnarray}
 \|\boldsymbol{\nabla}v_E\|_K^2
 &=&
 \boldsymbol a^TG_K\boldsymbol a,
 \qquad
 \sum_{e\subset\partial K}|e|
 \|\partial_{n_K}v_E\|_e^2
 =
 \boldsymbol a^TT_K\boldsymbol a.
 \label{eq:appendix-quadratic-representations}
\end{eqnarray}
Their explicit expressions are
\begin{eqnarray}
 G_K
 &=&
 \begin{pmatrix}
 |K|&0&0\\
 0&|K|&0\\
 0&0&\displaystyle
       \frac{81}{80|K|}\sum_{i=1}^3L_i^2
 \end{pmatrix},\,
 T_K =
 \begin{pmatrix}
 \displaystyle\sum_{i=1}^3L_i^2
       \boldsymbol n_i\boldsymbol n_i^T
 &
 \displaystyle-\frac9{4|K|}
       \sum_{i=1}^3L_i^3\boldsymbol n_i
 \\[2mm]
 \displaystyle-\frac9{4|K|}
       \left(\sum_{i=1}^3L_i^3\boldsymbol n_i\right)^T
 &
 \displaystyle\frac{243}{40|K|^2}
       \sum_{i=1}^3L_i^4
 \end{pmatrix},
 \label{eq:appendix-geometric-T}
\end{eqnarray}
where the upper-left block of $T_K$ is $2\times2$.
The matrix $G_K$ is symmetric positive definite,
and the optimal local constant satisfies
\begin{eqnarray}
 C_{E,K}
 &=&
 \max_{\boldsymbol a\ne0}
 \frac{\boldsymbol a^TT_K\boldsymbol a}
      {\boldsymbol a^TG_K\boldsymbol a}
 =
 \lambda_{\max}(G_K^{-1/2}T_KG_K^{-1/2}),
 \label{eq:appendix-spectral-CE}
\end{eqnarray}
where $\lambda_{\max}$ denotes the largest eigenvalue
and $G_K^{-1/2}$ is the inverse of the symmetric
positive definite square root of $G_K$.
In particular, for $C>0$, positive definiteness of
$CG_K-T_K$ implies $C_{E,K}<C$.
\end{lemma}

\begin{proof}
We first compute $G_K$ using
$(\phi_1,\phi_2,\phi_3)=(x,y,b_K)$.
Since $\boldsymbol{\nabla}x=(1,0)$ and
$\boldsymbol{\nabla}y=(0,1)$, its primal entries are
\begin{eqnarray*}
 (G_K)_{11}=(G_K)_{22}=\int_K 1 \,dx = |K|,
 \qquad (G_K)_{12}=(G_K)_{21}=0.
\end{eqnarray*}
The primal--bubble entries vanish by integration
by parts:
$$
 (G_K)_{13}
 =
 \int_K\partial_x b_K \,dx
 =\int_{\partial K}b_K n_{K,x}\,ds=0,
 (G_K)_{23}
 =\int_K\partial_y b_K \,dx
 =\int_{\partial K}b_K n_{K,y}\,ds=0,
$$
because $b_K=0$ on $\partial K$.
The remaining mixed entries vanish by symmetry. Finally,
\begin{eqnarray*}
 (G_K)_{33}
&=&
\int_K \boldsymbol{\nabla}b_K\cdot
        \boldsymbol{\nabla}b_K\,dx
=\frac{81}{80|K|}\sum_{i=1}^3L_i^2, \qquad b_K=27\ell_1\ell_2\ell_3.
\end{eqnarray*}

We next compute $T_K$ by evaluating the normal
derivatives on each edge $e_i$.
Note that
$$
\partial_{n_i}x
=\boldsymbol{\nabla}x\cdot\boldsymbol n_i
=(1,0)\cdot(n_{i,x},n_{i,y})
=n_{i,x}, \qquad
\partial_{n_i}y
=\boldsymbol{\nabla}y\cdot\boldsymbol n_i
=n_{i,y}.
$$

On edge $e_i$, the barycentric coordinate $\ell_i$
vanishes. Thus, for $\{i,j,k\}=\{1,2,3\}$,
\begin{eqnarray*}
 \boldsymbol{\nabla}b_K|_{e_i}
 &=&
 27\ell_j\ell_k\boldsymbol{\nabla}\ell_i,
 \qquad
 \boldsymbol{\nabla}\ell_i
 =-\frac{L_i}{2|K|}\boldsymbol n_i.
\end{eqnarray*}
Parametrize $e_i$ by
$\boldsymbol x(t)=(1-t)\boldsymbol x_j+t\boldsymbol x_k$,
$t\in[0,1]$.
Comparison with the barycentric representation
$\boldsymbol x(t)=
\ell_i(\boldsymbol x(t))\boldsymbol x_i+
\ell_j(\boldsymbol x(t))\boldsymbol x_j+
\ell_k(\boldsymbol x(t))\boldsymbol x_k$
gives $\ell_i(\boldsymbol x(t))=0$,
$\ell_j(\boldsymbol x(t))=1-t$ and
$\ell_k(\boldsymbol x(t))=t$. Therefore,
\begin{eqnarray*}
 \partial_{n_i}b_K(\boldsymbol x(t))
 &=&
 -\frac{27L_i}{2|K|}
 \ell_j(\boldsymbol x(t))\ell_k(\boldsymbol x(t))
 =-\frac{27L_i}{2|K|}t(1-t).
\end{eqnarray*}
Although $b_K$ vanishes on the edge, its normal
derivative generally does not.
Moreover, the arc length measured from
$\boldsymbol x_j$ is
$$
s(t)=|\boldsymbol x(t)-\boldsymbol x_j|
=t|\boldsymbol x_k-\boldsymbol x_j|=tL_i.
$$
Hence $ds=L_i\,dt$ and $|e_i|\,ds=L_i^2\,dt$.

Writing $\boldsymbol x_m(t)$ for the parametrization
of edge $e_m$, the matrix entries \eqref{eq:appendix-reference-matrices} become
$$
(T_K)_{ij}
=
\sum_{m=1}^3L_m^2
\int_0^1
\partial_{n_m}\phi_i(\boldsymbol x_m(t))\,
\partial_{n_m}\phi_j(\boldsymbol x_m(t))\,dt,
\qquad i,j=1,2,3.
$$
For the primal entries, this gives
\begin{eqnarray*}
 (T_K)_{11}
 &=&
 \sum_mL_m^2n_{m,x}^2,
 \qquad
 (T_K)_{12}=(T_K)_{21}
 =\sum_mL_m^2n_{m,x}n_{m,y},\\
 (T_K)_{22}=\sum_mL_m^2n_{m,y}^2.
\end{eqnarray*}
Using $\int_0^1t(1-t)\,dt=1/6$, the
primal--bubble entries are
\begin{eqnarray*}
 (T_K)_{13}
 &=&
 -\frac9{4|K|}\sum_mL_m^3n_{m,x},
 \qquad
 (T_K)_{23}
 =-\frac9{4|K|}\sum_mL_m^3n_{m,y},
\end{eqnarray*}
with $(T_K)_{31}=(T_K)_{13}$ and
$(T_K)_{32}=(T_K)_{23}$.
Finally,
\begin{eqnarray*}
 (T_K)_{33}
 &=&
 \sum_mL_m^2\int_0^1
 \left[-\frac{27L_m}{2|K|}t(1-t)\right]^2dt
 =\frac{243}{40|K|^2}\sum_mL_m^4,
\end{eqnarray*}
where $\int_0^1t^2(1-t)^2\,dt=1/30$.
Collecting these entries gives $T_K$ in
\eqref{eq:appendix-geometric-T}.

Finally, write $v_E=c_0+\sum_{i=1}^3a_i\phi_i$,
with $\boldsymbol a=(a_1,a_2,a_3)^T$.
The definitions of $G_K$ and $T_K$ give
\begin{eqnarray*}
 C_{E,K}
 &=&
 \sup_{\boldsymbol a\ne0}
 \frac{\boldsymbol a^TT_K\boldsymbol a}
      {\boldsymbol a^TG_K\boldsymbol a}.
\end{eqnarray*}
Since $G_K$ is symmetric positive definite,
the invertible change of variables
$\boldsymbol z=G_K^{1/2}\boldsymbol a$ yields
\begin{eqnarray*}
 C_{E,K}
 &=&
 \max_{\boldsymbol z\ne0}
 \frac{\boldsymbol z^T
 (G_K^{-1/2}T_KG_K^{-1/2})\boldsymbol z}
 {\boldsymbol z^T\boldsymbol z}
 =
 \lambda_{\max}(G_K^{-1/2}T_KG_K^{-1/2}),
\end{eqnarray*}
by the Rayleigh quotient characterization of the
largest eigenvalue of a symmetric matrix
\cite[Section~4.2]{horn-johnson:2013}. This proves \eqref{eq:appendix-spectral-CE}.

Moreover, if $CG_K-T_K$ is positive definite, then
\begin{eqnarray*}
 \boldsymbol a^TT_K\boldsymbol a
 &<&
 C\boldsymbol a^TG_K\boldsymbol a
 \qquad\forall\boldsymbol a\ne0.
\end{eqnarray*}
Evaluating this inequality at a maximizing vector
gives $C_{E,K}<C$.
\end{proof}

\subsection{Verification on the experimental meshes}

For the reference triangle
$\widehat K=\{(x,y):x\ge0,\ y\ge0,\ x+y\le1\}$,
substitution of its geometry into
\eqref{eq:appendix-geometric-T} gives
\begin{equation}
 G_{\widehat K}
 =
 \begin{pmatrix}
 \frac12&0&0\\
 0&\frac12&0\\
 0&0&\frac{81}{10}
 \end{pmatrix},
 \quad
 T_{\widehat K}
 =
 \begin{pmatrix}
 2&1&-\frac92\\
 1&2&-\frac92\\
 -\frac92&-\frac92&\frac{729}{5}
 \end{pmatrix},
 \quad
 B_{\widehat K}
 =
 \begin{pmatrix}
 4&2&-\sqrt5\\
 2&4&-\sqrt5\\
 -\sqrt5&-\sqrt5&18
 \end{pmatrix},
 \label{eq:appendix-reference-GT}
\end{equation}
where
$B_{\widehat K}
=G_{\widehat K}^{-1/2}T_{\widehat K}G_{\widehat K}^{-1/2}$.
Its eigenvalues are $2$, $12-\sqrt{46}$ and
$12+\sqrt{46}$. Therefore,
\begin{eqnarray}
 C_{E,\widehat K}
 &=&
 12+\sqrt{46}\approx18.7823299831.
 \label{eq:appendix-reference-CE}
\end{eqnarray}

This value is preserved under translation,
rotation, reflection and uniform scaling.
Indeed, under
$\boldsymbol x=\boldsymbol x_0+sQ\widehat{\boldsymbol x}$,
with $s>0$ and $Q$ orthogonal, gradients and normal
derivatives scale by $s^{-1}$, area measure by $s^2$,
and both edge length and line measure by $s$.
Thus the numerator and denominator of
\eqref{eq:appendix-local-CE} are unchanged.
The structured meshes considered here consist
of right isosceles triangles similar to $\widehat K$,
so
\begin{eqnarray}
 C_E
 &=&
 12+\sqrt{46}<19<36=\sigma_0
 \label{eq:appendix-structured-CE}
\end{eqnarray}
on every structured mesh used in the experiments.

A general affine transformation need not preserve
this constant. For the unstructured meshes used
in the experiments, we therefore evaluate $G_K$
and $T_K$ on each physical triangle and numerically
compute the largest eigenvalue of
$G_K^{-1/2}T_KG_K^{-1/2}$.
Table~\ref{tab:appendix-unstructured-CE} reports
the maximum over each mesh.

\begin{table}[htbp]
\centering
\caption{Numerically computed enriched normal-flux
constants on the unstructured meshes used in
the experiments.}
\label{tab:appendix-unstructured-CE}
\begin{tabular}{crc}
\toprule
Mesh level & Triangles
& Approximate $\max_K C_{E,K}$\\
\midrule
8  & 128  & 23.618798\\
16 & 512  & 25.688523\\
32 & 2048 & 25.954858\\
40 & 3200 & 28.113213\\
64 & 8192 & 27.717413\\
\bottomrule
\end{tabular}
\end{table}

All computed values are below $29$, supporting
the choice $\sigma_0=36$ on these meshes.
This choice is also motivated by
\citet[p.~57, Table~2.3]{riviere:2008}, where
$\sigma=36$ is used for cubic SIPG approximations.
For the present formulation, coercivity is supported
by the exact structured-mesh result
\eqref{eq:appendix-structured-CE} and the numerical
eigenvalue verification on the unstructured meshes.
Using the computed values of $C_E$, we obtain
numerically
\begin{eqnarray*}
 \alpha_*
 =1-\sqrt{\frac{C_E}{36}}
 &>&
 1-\sqrt{\frac{29}{36}}
 \approx0.1025>0.
\end{eqnarray*}
This verification concerns the experimental meshes;
other triangulations require a separate assessment.

\section*{Statements and Declarations}

\bmhead{Funding}
Isaac P. Santos and Lucia Catabriga were supported by the
Funda\c{c}\~ao de Amparo \`a Pesquisa e Inova\c{c}\~ao
do Esp\'irito Santo (FAPES).
Enéas Mendes de Jesus was supported by CAPES.
This study was financed in part by the Coordena\c{c}\~ao de
Aperfei\c{c}oamento de Pessoal de N\'ivel Superior - Brasil
(CAPES) - Finance Code 001.

\bmhead{Competing interests}
The authors declare that they have no competing interests.

\bmhead{Author contributions}
All authors contributed equally to this work.

\bmhead{Data and code availability}
The code used for the numerical experiments is available on GitHub at
\url{https://github.com/isaacpsantos/Analysis-hybrid-two-scale-method---2026}.

\bmhead{Use of generative AI}
ChatGPT (OpenAI) was used as an auxiliary tool in manuscript preparation,
mathematical discussions and computational implementation. The authors are responsible for the mathematical arguments,
numerical results and final manuscript.

\endgroup
{\bibliography{sn-bibliography}}
\end{document}